\documentclass[11pt,reqno]{amsart}
\usepackage[T1]{fontenc}
\usepackage{lmodern,mathtools,amssymb,amsthm,enumitem}
\usepackage[expansion=false]{microtype}
\usepackage[a4paper,textwidth=154mm,textheight=226mm,centering]{geometry}
\usepackage{cite,bm,booktabs,tabularx}
\usepackage[user]{zref}
\usepackage[hidelinks]{hyperref}
\hypersetup{pdftitle={Convexity, reflection symmetry and uniqueness of the profile curve of a self-shrinking torus of revolution},pdfauthor={Peng Peng},bookmarksnumbered=true}
\newtheorem{theorem}{Theorem}[section]
\newtheorem{lemma}[theorem]{Lemma}
\newtheorem{proposition}[theorem]{Proposition}

\newtheorem*{maintheorem}{Main Theorem}
\newtheorem*{intersectionlemma}{Lemma}
\theoremstyle{remark}
\newtheorem{remark}[theorem]{Remark}
\numberwithin{equation}{section}
\allowdisplaybreaks[2]
\makeatletter
\newcommand{\symdef}[2]{\ifmeasuring@\else\zlabel{def:#1}\fi\bm{#2}}
\newcommand{\sympage}[1]{%
  \edef\defpage{\zref@extractdefault{def:#1}{page}{1}}%
  \hyperlink{page.\defpage}{\defpage}}
\makeatother
\newcommand{\notationtable}[1]{%
  \noindent\begin{tabularx}{\linewidth}{@{}>{\raggedright\arraybackslash}p{65pt}>{\raggedright\arraybackslash}Xr@{}}
  \toprule
  \textbf{Symbol}&\textbf{Meaning}&\textbf{Page}\\
  \midrule
  #1%
  \bottomrule
  \end{tabularx}\par}
\newcommand{\notationgroup}[1]{%
  \addlinespace[.6em]\multicolumn{3}{@{}l}{\textbf{#1}}\\[.2em]}
\newcommand{\entry}[3]{$#2$ & #3 & \sympage{#1}\\}

\title[The profile curve of a self-shrinking torus]{Convexity, reflection symmetry and uniqueness of the profile curve of a self-shrinking torus of revolution}
\author{Peng Peng}
\address{School of Mathematical Sciences, Fudan University, Shanghai 200433, P.R. China}
\email{20110180011@fudan.edu.cn}
\begin{document}

\begin{abstract}
Let $\symdef{dim}{n}\geq2$. We study the simple closed profile curves of rotationally
symmetric self-shrinkers in $\mathbb R^{n+1}$. We first prove that
such a curve is strictly convex. We give five proofs of its symmetry
with respect to the $r$-axis. In particular, by comparing the two
branches of the curve at equal distances from the origin, we can
locate the horizontal tangencies of the graphs $r=u(x)$ without first proving convexity.
Finally, we study the variation of the tangent angle with respect to
the initial radius. An integral iteration gives the monotonicity of the
two loci of first horizontal points of the inverse graphs in the strip $0<x<\sqrt2$ and hence
the uniqueness of the profile curve.
\end{abstract}
\maketitle

\section*{Introduction}
A hypersurface $\symdef{surface}{\Sigma}$ in $\mathbb R^{n+1}$ is called a self-shrinker
if its mean curvature vector satisfies
\[
 \symdef{mean}{\vec H}+\frac12\symdef{position}{\vec X}^{\bm{\perp}}=0,
\]
where $\vec X$ denotes the position vector and $\perp$ denotes orthogonal projection onto the normal space. In 1992, Angenent
\cite{Angenent} used the shooting method to construct a compact,
embedded, rotationally symmetric self-shrinker diffeomorphic to
$\mathbb S^1\times\mathbb S^{n-1}$. For another proof of existence
and a generalization to $f$-minimal hypersurfaces, see
\cite{PengC,PengE}.

Let $\symdef{profile}{\Gamma}(\symdef{arc}{s})=(\symdef{coords}{x}(s),\bm{r}(s))$ be a curve in the upper half-plane
parametrized by Euclidean arclength $s$. A dot denotes differentiation with respect to $s$. Rotating $\Gamma$ about the
$x$-axis gives a self-shrinker if and only if
\begin{equation*}\tag{1}\label{arc}
 \dot x=\cos\bm{\theta},\qquad \dot r=\sin\theta,\qquad
 \dot\theta=\left(\frac{n-1}{r}-\frac r2\right)\cos\theta
                 +\frac x2\sin\theta,
\end{equation*}
where $\theta$ denotes the angle that the tangent vector makes with
the positive direction of the $x$-axis. We are interested in the
following result.

\begin{maintheorem}
Let $n\geq2$. There exists exactly one simple closed profile curve
in $r>0$ satisfying \eqref{arc}, up to reparametrization. It has
strictly positive curvature in the counterclockwise orientation and
is symmetric with respect to the $r$-axis. Consequently, up to
orthogonal transformations, Angenent's torus is the unique compact
embedded rotationally symmetric self-shrinker of type
$\mathbb S^1\times\mathbb S^{n-1}$.
\end{maintheorem}

Yile Liu~\cite{Liu} was the first to prove uniqueness in all dimensions
$n\ge2$ under the assumption of reflection symmetry. He communicated
his proof to the author on October~7, 2026. See also~\cite[p.~2]{PengU}.

Without assuming reflection symmetry, Duan~\cite{Duan} proved the
result for $n=2$. Perdomo and Wei~\cite{PW} and Figueiredo~\cite{Fig}
proved it for all $n\ge2$. Here we give alternative proofs by studying
the ordinary differential equations for the profile curve.

This paper continues the author's doctoral dissertation~\cite{PengThesis},
submitted to Fudan University in March 2026. The existence theorem
for rotationally symmetric embedded $f$-minimal tori in~\cite{PengE}
and the comparison theorems for the profile curve equation in~\cite{PengC}
are based on Chapters~3 and~4 of the dissertation, respectively.
In Chapter~4 we also proved that the two curves of horizontal points
intersect. In~\cite[Theorem~1.1]{PengU} we used the comparison theorem
to prove uniqueness under the assumption of reflection symmetry.

For convenience, we write $\Gamma$ locally as the graph of $r=\bm{u}(x)$
or $x=\bm{g}(r)$. We denote by $\bm{\varphi}=\arctan g^{\symdef{prime}{\prime}}$ the angle measured
from the positive direction of the $r$-axis towards the $x$-axis.
Primes denote derivatives with respect to the independent variable of the graph in question.
Thus $u'$ is taken with respect to $x$ and $g'$ with respect to $r$.
The angle $\theta$ depends on the orientation of $\Gamma$, whereas $\varphi$ is chosen in $(-\pi/2,\pi/2)$.
As in \cite{PengC}, we call a point a horizontal point of $u$ if
$u'=0$, and a vertical point of $u$ if $|u'|=\infty$. The same
terminology will be used for $g$. Thus a horizontal point of $u$
is a vertical point of $g$.

Suppose that $u(\symdef{data}{c})=\bm{R}$ and $u'(c)=0$. If $c=0$, the uniqueness
theorem for ordinary differential equations gives the desired
symmetry. The difficulty is to show that $c=0$. Consider the two
inverse functions $\symdef{inv}{g_1}>\bm{g_2}$ near this point. Although their
derivatives tend to opposite infinities, the sum of their derivatives
has a finite limit proportional to $c$. This suggests comparing
$g_1$ and $-g_2$ by successive integration.

In Section~\ref{weightedsection} we prove strict convexity and compare
the weighted curvatures at the two ends of a horizontal chord.
In Sections~\ref{iterationsection} and~\ref{pairedsection} we give
two proofs of symmetry by iteration. In Sections~\ref{distsection}
and~\ref{directsection} we return to the lower and upper graphs $\symdef{graphs}{u_1}<\bm{u_2}$ and
prove that their horizontal points lie on the $r$-axis without using
the strict convexity of the profile. We then prove the Main Theorem
by studying the two loci of first horizontal points of the inverse graphs in~\eqref{g}. The
comparison of the angles needed in this last step is proved in
Appendix~\ref{shooting}. This argument does not require the positivity
of the quantity in~\eqref{eta} used in~\cite{PengC,PengU}.

We use boldface when introducing notation. A list of symbols with
page references is given at the end of the paper, starting on
page~\pageref{notation}.

\section{Convexity and symmetry of the profile curve}\label{weightedsection}

Let $\Gamma$ be a simple closed solution of \eqref{arc} in $r>0$.
Throughout the paper we write
\[
 \symdef{cyl}{r_0}=\sqrt{2(n-1)},\qquad
 \symdef{coef}{A}(r)=\frac{n-1}{r}-\frac r2,\qquad
 \symdef{radwt}{\rho}(r)=|r|^{n-1}e^{-r^2/4}.
\]
The graph equations for $r=u(x)$ and $x=g(r)$ are
\begin{equation}\label{ode}
 \frac{u''}{1+(u')^2}=A(u)+\frac{x}{2}u',
 \qquad
 \varphi'=\frac{g''}{1+(g')^2}=-Ag'-\frac g2,\qquad
 \varphi=\arctan g'.
\end{equation}
These equations follow from \eqref{arc} by taking $u'=\tan\theta$
and $g'=\cot\theta$, respectively. The line $r=r_0$ generates the round self-shrinking cylinder
$\mathbb R\times\mathbb S^{n-1}(r_0)$.

\subsection{The horizontal points of the two graphs}
At a vertical point of $u$ we have $g'=0$ and $g''=-x/2$.
If $x=0$ there, uniqueness gives the line $x=0$. Hence each
maximum of $x$ is positive and each minimum is negative. In
particular $\symdef{xends}{x_-}=\min_\Gamma x<0<\bm{x_+}=\max_\Gamma x$.

By periodic continuation in arclength, $\Gamma$ is complete. Since
it is simple, \cite[Proposition~2(2)]{KM} excludes two vertical
points in $x>0$. The reflection $(x,r,\theta)\mapsto(-x,r,\pi-\theta)$
preserves \eqref{arc}, so there cannot be two in $x<0$ either.
Thus $x_-$ and $x_+$ are attained exactly once and there are no
other vertical points. It follows that $\Gamma$ is the union of the lower
and upper graphs $u_1<u_2$ on $(x_-,x_+)$ and their common endpoints. The signs in $x_-+$ and $x_+-$ indicate limits from the interior.
Moreover,
\begin{equation}\label{ends}
 u_1'(x_-+)=-\infty,\quad u_1'(x_+-)=+\infty,\qquad
 u_2'(x_-+)=+\infty,\quad u_2'(x_+-)=-\infty .
\end{equation}

For $\symdef{index}{i}=1,2$, let $\symdef{Fi}{F_i}=u_i^2-xu_i u_i'$. We recall the following
comparison. See \cite[Lemma~3]{Duan}, \cite[Lemma~2.3]{PW}
and \cite[Proposition~5.4]{Fig}.

\begin{lemma}\label{upper}
For $x_-<x<x_+$, we have $F_1(x)<2n<F_2(x)$.
\end{lemma}
\begin{proof}
For either graph we write $\symdef{F}{F}=u^2-xuu'$. We use the identities of
Peng~\cite[Lemma~2.1,
(2.1), (2.3)--(2.5)]{PengU} and, for $n=2$, Duan~\cite[(3)--(4)]{Duan},
who writes $\symdef{duan}{S}$ for $F$. Differentiation of~\eqref{ode} gives
\begin{align}
 2uu''&=(1+(u')^2)(r_0^2-F),\qquad F'=\frac{u'}u F-xuu'',\label{uF}\\
 F''-\frac{x}{2}(1+(u')^2)F'&=xu'u''(F-2n).\label{F}
\end{align}
These identities make no assumption on $u'(0)$. On the upper graph $F$ tends
to $+\infty$ at both ends and $F(0)>0$. At a zero,
$F'=-(n-1)x(1+(u')^2)$. Thus on $x>0$ any zero
would be a crossing from positive to negative, contrary to the
limit at $x_+$. Reflecting the graph gives the assertion on $x<0$.

At an interior minimum, \eqref{uF} and~\eqref{F} give
$F''=F(u'/u)^2(F-2n)$. A minimum below $2n$ would require $u'=0$,
hence $x=0$ since $u''=0$ there would give the cylinder.
At this point $F''=F'''=0$ and
$F^{(4)}=2(u'')^2(F-2n)<0$ by~\eqref{F}, a contradiction.
Equality at a minimum would give $F\equiv2n$ by uniqueness in
\eqref{F}, which is impossible by the endpoint behavior.

Similarly, on the lower graph $F$ tends to $-\infty$ at both ends.
At a maximum above $2n$, we would have $F''>0$ if $u'\ne0$ and
$F^{(4)}>0$ with the first three derivatives zero if $u'=0$.
Equality is again excluded by uniqueness.
\end{proof}

The following proof of the assertion for the lower graph uses
only the estimate for the upper graph. We compare $u_1$ with
a family of graphs joining the cylinder to $u_2$.

\begin{lemma}\label{count}
The upper graph has one stationary point, a maximum. The lower graph
has one stationary point, a minimum.
\end{lemma}
\begin{proof}
The upper assertion follows from~\eqref{uF} and~\eqref{ends}.
At any horizontal tangent $2uu''=r_0^2-u^2\ne0$ by uniqueness.
A lower local maximum would have a minimum on either side by~\eqref{ends}.
Thus it lies in a component $(\symdef{component}{\alpha},\bm{\beta})$ of $\{u_1>r_0\}$
with both endpoints interior. Choose the constant $\symdef{contact}{t}$ and the comparison function $\bm{\bar u}$ by
\[
 t=\max_{[\alpha,\beta]}\frac{u_1^2-r_0^2}{u_2^2-r_0^2}\in(0,1),
 \qquad \bar u=\sqrt{(1-t)r_0^2+t u_2^2}.
\]
Then $u_1\le\bar u$ with an interior point of contact.
Using $\bar u\bar u'=t u_2u_2'$, we obtain
\begin{align*}
 &2\bar u\left[\bar u''-(1+(\bar u')^2)
 \left(A(\bar u)+\tfrac x2\bar u'\right)\right]\\
 &\hspace{12mm}=-\frac{t(1-t)(u_2')^2}{\bar u^2}
 \left[r_0^2(F_2-2n)+t u_2^2(F_2-r_0^2)\right]\le0 .
\end{align*}
Since $A$ decreases, $(\arctan u_1'-\arctan\bar u')'\ge
x(u_1'-\bar u')/2$, strictly except possibly at the upper maximum.
To see this last comparison explicitly, write
\[
 u_1'-\bar u'=(\arctan u_1'-\arctan\bar u')
 \int_0^1\frac{ds}{\cos^2\big(s\arctan u_1'+(1-s)\arctan\bar u'\big)} .
\]
The coefficient is positive and continuous. Multiplying the
differential inequality for the angle difference by the corresponding
integrating factor and integrating from the point of contact gives
$u_1'>\bar u'$ to its right, a contradiction.
Two minima would require an intervening maximum.
\end{proof}

\begin{remark}
One can also use the Wronskian in \cite[(8)]{Duan}.
In fact, for either graph we have
\begin{equation}\label{squared}
 (u^2)''-\frac{x}{2}(u^2)'+u^2-r_0^2=(2n-F)(u')^2.
\end{equation}
By Lemma~\ref{upper}, on the interval $(\alpha,\beta)$ above,
\[
 \left[e^{-x^2/4}\big((u_2^2-r_0^2)(u_1^2)'
              -(u_1^2-r_0^2)(u_2^2)'\big)\right]'\ge0.
\]
The expression in brackets is positive at $\alpha$ and negative at
$\beta$, a contradiction. Compare \cite[Proposition~4]{Duan}
and \cite[Propositions~5.5--5.6]{Fig}.
\end{remark}

\begin{proposition}\label{convex}
The profile curve $\Gamma$ is strictly convex and its curvature
is nowhere zero.
\end{proposition}
\begin{proof}
Denote the unique zero of $u_1'$ by $\symdef{xzero}{x_0}$.
Since $x_-<0<x_+$ and the endpoint radii are positive, \eqref{ends} gives $F_1\to-\infty$ at both ends. Thus $u_1''>0$ near both ends by \eqref{uF}. We recall the sign argument of Peng~\cite[Lemma~2(i)]{PengC}. At any zero of $u_1''$, differentiating \eqref{ode} gives
\[
 u_1'''=-\frac{n-1}{u_1^2}\big(1+(u_1')^2\big)u_1'.
\]
On $(x_0,x_+)$ every such zero would be a strict crossing from positive to negative, contradicting positivity near $x_+$. On $(x_-,x_0)$ every crossing would be from negative to positive, contradicting positivity near $x_-$. Finally, $u_1''(x_0)>0$ by nondegeneracy.

The inequalities $u_1''>0$ and $u_2''<0$ give strict convexity. Going counterclockwise, $x$ increases on the lower graph and decreases on the upper one. The respective curvatures are
\[
 \frac{u_1''}{(1+(u_1')^2)^{3/2}}>0,\qquad -\frac{u_2''}{(1+(u_2')^2)^{3/2}}>0.
\]
At either vertical point of $u$, \eqref{arc} gives
$|\dot\theta|=|x|/2>0$. Hence $\dot\theta>0$ everywhere.
\end{proof}

\subsection{Comparison of the weighted curvatures}
Let $\symdef{rends}{a}=\min_\Gamma r$ and $\bm{b}=\max_\Gamma r$. By Lemma~\ref{count}
and \eqref{ode}, $0<a<r_0<b$.
Removing the points where $r=a$ and $r=b$ gives two graphs $x=g_1(r)$ and $x=g_2(r)$ on $(a,b)$ with $g_1>g_2$. They extend continuously to the endpoints and
\[
 g_1(a)=g_2(a),\qquad g_1(b)=g_2(b).
\]
With $u=u_1$ near $a$ and $u=u_2$ near $b$, differentiating $u(g_i(r))=r$ near each endpoint gives $u'(g_i(r))g_i'(r)=1$. Since $g_1$ and $g_2$ take values to the right and left of the extremum, respectively, we have
\begin{equation}\label{symend}
\begin{aligned}
\lim_{r\to a^+}g_1'(r)&=\lim_{r\to a^+}(-g_2'(r))=+\infty,\\
\lim_{r\to b^-}g_1'(r)&=\lim_{r\to b^-}(-g_2'(r))=-\infty.
\end{aligned}
\end{equation}

\begin{theorem}\label{symmetry}
The profile curve $\Gamma$ is symmetric with respect to the $r$-axis.
More precisely,
\[
 g_1(r)+g_2(r)=0\quad(a\le r\le b),\qquad
 u_i'(x)=0\ \Longleftrightarrow\ x=0\quad(i=1,2).
\]
\end{theorem}

Our first proof is motivated by the moving plane method of Li and
Nirenberg \cite[Theorem~1.4 and Section~3]{Li}. In the present
coordinates, their condition S says that each horizontal tangent is
a supporting line. They assume an ordering of the curvatures at the
two ends of each horizontal chord. Here we use the profile curve
equation to compare the weighted curvatures. For comparisons of
the angles at the same radius, see \cite[Proposition~7]{Duan}
and \cite[Proposition~5.14]{Fig}.

For each graph $x=g_i(r)$, $i=1,2$, let $\symdef{ang}{\varphi_i}=\arctan g_i'$
be its angle measured from the direction of increasing $r$ towards
the positive $x$-axis, with $-\pi/2<\varphi_i<\pi/2$. Then
\begin{equation}\label{iterangles}
 \varphi_i'=\frac{g_i''}{1+(g_i')^2}=-\frac{g_i}{2}-Ag_i'.
\end{equation}
For the two inverse branches we use the weights
\begin{equation}\label{weight}
 \symdef{weights}{W_i}=\rho\,e^{-g_i^2/4}\cos\varphi_i
     =\frac{\rho\,e^{-g_i^2/4}}{\sqrt{1+(g_i')^2}} .
\end{equation}
The length density of the Angenent metric is
$r^{n-1}e^{-(x^2+r^2)/4}$. Multiplying it by the absolute value
of the radial component of the unit tangent gives $W_i$. In fact,
\[
 W_i=r^{n-1}e^{-(x^2+r^2)/4}|\dot r|
     =r^{n-1}e^{-(x^2+r^2)/4}|\sin\theta|.
\]
For the metric and the arclength equations see the survey of
Drugan, Lee and Nguyen~\cite[Section~3.3 and (5.2)]{DLN}.

On the two arcs considered by Liu, $W_i$ is precisely his integrating
factor $wt$ in~\cite[(4.19)--(4.23), (4.41)]{Liu}.
Liu uses the letter $W$ for a Wronskian in~\cite[(4.16)]{Liu}.
The same integrating factor
occurs as $m_1$ in the proof of Duan's Lemma~11 for $n=2$
\cite[pp.~13--14]{Duan}, and as $C_0$ in
Figueiredo~\cite[Lemma~4.8]{Fig}. In the notation of Perdomo and
Wei~\cite[Section~2]{PW} it is their length density times $|r_s|$.
The calculation below holds on each regular inverse graph.

Differentiating \eqref{weight} and using \eqref{iterangles} gives
\begin{equation}\label{logW}
 \frac{W_i'}{W_i}=A-\frac{g_i g_i'}2-g_i'\varphi_i'
                 =A(1+(g_i')^2).
\end{equation}
In particular,
\begin{align}
 (W_i^2)'&=2A\rho^2 e^{-g_i^2/2},\label{symWi}\\
 (g_i'W_i)'&=-\frac{g_i}2(1+(g_i')^2)W_i.\label{symgWi}
\end{align}
The second identity is the graph form of the first equation
in~\cite[Lemma~2.2, (2.5)]{PW}. Since $A'=-1/2-(n-1)/r^2$, we have
$\varphi_i''=(n-1)g_i'/r^2-Ag_i''$. Using \eqref{logW} again yields
\begin{equation}\label{iterweighted}
 (\varphi_i'W_i)'=\frac{n-1}{r^2}g_i'W_i .
\end{equation}
For a planar self-shrinking curve, the product of its signed curvature
and $e^{-(x^2+r^2)/4}$ is constant in our normalization. See
Drugan, Lee and Nguyen~\cite[Theorem~1(1)]{DLN}.
Formally setting $n=1$ in~\eqref{iterweighted} gives this first integral.

By convexity $g_1$ is concave and $g_2$ is convex. In the
counterclockwise orientation their curvatures are
$-\varphi_1'\cos\varphi_1$ and $\varphi_2'\cos\varphi_2$.
Multiplying each by the density $\rho e^{-x^2/4}$ at the corresponding
endpoint of the chord gives the weighted curvature difference
\begin{equation}\label{symZ}
 \symdef{curvature}{Z}=-\varphi_1'W_1-\varphi_2'W_2
  =\frac{g_1W_1+g_2W_2}{2}+A(g_1'W_1+g_2'W_2).
\end{equation}
By \eqref{iterweighted},
\begin{equation}\label{symZprime}
 Z'=-\frac{n-1}{r^2}(g_1'W_1+g_2'W_2).
\end{equation}
By \eqref{symend}, $W_1$ and $W_2$ tend to zero at both endpoints. At each endpoint $g_1$ and $g_2$ agree, while the limits of $g_1'/\sqrt{1+(g_1')^2}$ and $g_2'/\sqrt{1+(g_2')^2}$ are opposite. Hence
\[
 \lim_{r\to a^+}(g_1'W_1+g_2'W_2)
=\lim_{r\to b^-}(g_1'W_1+g_2'W_2)=0.
\]
It follows from \eqref{symZ} that $Z$ extends continuously to $[a,b]$ with $Z(a)=Z(b)=0$.

\begin{proof}[First proof of Theorem~\ref{symmetry}]
It suffices to prove $g_1=-g_2$, since reflection then preserves each
of $u_1$ and $u_2$, and Lemma~\ref{count} applies.
If $g_1(a)=0$ or $g_1(b)=0$, then $u(x)$ and $u(-x)$ satisfy \eqref{ode} with the same initial data at $x=0$. Hence $g_1=-g_2$ near the corresponding endpoint. Since $g_1$ and $-g_2$ both satisfy \eqref{ode}, they coincide on $(a,b)$ by uniqueness.

Suppose symmetry fails. Then $g_1(a)g_1(b)\neq0$ and the zero set
of $g_1+g_2$ is compact in $(a,b)$.
If there is no zero, take $\symdef{interval}{I}=[a,b]$. If there is a zero in $(a,r_0]$,
let $\symdef{rz}{r_*}$ be the first and set $I=[a,r_*]$. If all zeros lie above $r_0$ and at least one exists, let $r_*$
be the last zero and set $I=[r_*,b]$. After replacing $(g_1,g_2)$
by $(-g_2,-g_1)$ if necessary,
we have $g_1+g_2>0$ in the interior of $I$.

We claim $W_1<W_2$ on $I\cap(a,b)$. In the interior of $I$,
$g_1^2>g_2^2$, so by \eqref{symWi} the derivative of $W_1^2-W_2^2$
is negative for $r<r_0$ and positive for $r>r_0$. Both weights vanish
at $a$ and $b$. For $r\in I\cap(a,b)$ integrate from $a$ if $r\leq r_0$
and backwards from $b$ if $r>r_0$. By construction the integration
interval lies in $I$, which gives the strict inequality even at
$r_*$ when $I\ne[a,b]$.

We have $Z(a)=Z(b)=0$. If $I\ne[a,b]$, then $g_1(r_*)=-g_2(r_*)>0$
and $A(r_*)(g_1'+g_2')(r_*)\leq0$ by the choice of $r_*$.
Since $\sin(\arctan t)$ is odd and strictly increasing, $g_1'W_1+g_2'W_2$
has the sign of $g_1'+g_2'$ at $r_*$. Thus \eqref{symZ} gives
\[
 Z(r_*)\leq\frac{g_1(r_*)}2\big(W_1(r_*)-W_2(r_*)\big)<0.
\]

Near an endpoint $a$ or $b$ belonging to $I$, both branches are
positive. By \eqref{symgWi}, $(g_1'W_1+g_2'W_2)'<0$ there.
Since $g_1'W_1+g_2'W_2$ tends to zero at the endpoint, \eqref{symZprime}
gives $Z'>0$ near $a$ if $a\in I$, and $Z'<0$ near $b$ if $b\in I$.
In either case $Z>0$ just inside $I$.

Thus $Z$ attains a positive maximum at an interior point of $I$, where $Z'=0$ and $Z''\leq0$. At this point, \eqref{symZprime} and \eqref{symZ} imply that
\[
 g_1'W_1=-g_2'W_2,\qquad g_1W_1+g_2W_2=2Z.
\]
Differentiating \eqref{symZprime} and using \eqref{symgWi}, we obtain at this point
\begin{align*}
Z''&=-\frac{n-1}{r^2}(g_1'W_1+g_2'W_2)'\\
&=\frac{n-1}{2r^2}
\left[g_1W_1+g_2W_2+g_1(g_1')^2W_1+g_2(g_2')^2W_2\right]\\
&=\frac{n-1}{r^2}Z+\frac{n-1}{2r^2}(g_1'W_1)^2
 \left(\frac{g_1}{W_1}+\frac{g_2}{W_2}\right).
\end{align*}
Since $g_1>g_2$, $g_1+g_2>0$ and $0<W_1<W_2$, we have $g_1>0$ and
\[
 \frac{g_1}{W_1}+\frac{g_2}{W_2}
=g_1\left(\frac1{W_1}-\frac1{W_2}\right)+\frac{g_1+g_2}{W_2}>0.
\]
This gives $Z''>0$, contradicting maximality.
\end{proof}

\begin{remark}
The maximum argument uses only the two radial extrema and the
ordering $g_1>g_2$. Strict convexity gives the geometric interpretation
of the two terms in $Z$. The calculation at $Z'=0$ is related to
the weighted comparison in \cite[Lemma~2.6 and Theorem~2.7]{PW}.
\end{remark}

\section{A second proof of symmetry by integral iteration}\label{iterationsection}
\subsection{The initial values}
We use the signed radii in \cite{PengU}.
Removing the two points in Lemma~\ref{count} gives graphs $g_1>g_2$
between the extreme radii $a<r_0<b$. Start from the minimum with
$\symdef{signed}{R}=a$ and integrate to $\bm{\tau}=r_0$. To start from the maximum,
use the signed coordinate $r$ with $R=-b$ and $\tau=-r_0$.
The distance from the axis is then $|r|$. We keep the same notation for the
transformed graphs $x\mapsto -u(x)$ and $r\mapsto g_i(-r)$.
Thus $\varphi_i(r)$ is replaced by $-\varphi_i(-r)$,
$\varphi_i'(r)$ by $\varphi_i'(-r)$ and $W_i(r)$ by $W_i(-r)$.
Primes on inverse graphs always refer to the current coordinate.
Equation~\eqref{ode} is unchanged. In either case
$A(R)>0$, $A>0$ on $[R,\tau)$ and $A(\tau)=0$.

At the chosen end write $\symdef{displacement}{c}=g_1(R)=g_2(R)$ and $\varphi_i=\arctan g_i'$.
At the starting point the signed graph satisfies
$u''(c)=A(R)$ and $u'''(c)=cA(R)/2$. Inverting the Taylor expansion of $u$ gives
\begin{equation}\label{expand}
 g_i(r)=c+(-1)^{i+1}\sqrt{\frac{2(r-R)}{A(R)}}
 -\frac{c(r-R)}{6A(R)}+\symdef{bigO}{O}((r-R)^{3/2}).
\end{equation}
The inverse branches are smooth functions of $\sqrt{r-R}$ by the nondegenerate
minimum of the signed coordinate. Hence we may differentiate the expansions to obtain
\begin{equation}\label{limit}
 (g_1+g_2)(R)=2c,\qquad
 \lim_{r\downarrow R}(g_1'+g_2')=-\frac{c}{3A(R)} .
\end{equation}

Let $\symdef{chord}{w}=g_1-g_2$ and $\symdef{sum}{D}=g_1+g_2$. Thus $w$ is the length of the horizontal chord and
$D/2$ is the signed displacement of its midpoint from the $r$-axis.
We shall show that if $c>0$,
then $D>0$ and $D'<0$ up to and including $\tau$. The signs are
reversed if $c<0$. These assertions will be used separately at
the two ends of the profile.

\subsection{The determinant and the logarithmic ratio of the angle derivatives}
By Proposition~\ref{convex}, $\varphi_1'<0<\varphi_2'$ on
$(R,\tau]$ in either coordinate. Let
\begin{equation}\label{XY}
 \symdef{det}{X}=\frac{g_2g_1'-g_1g_2'}{\varphi_2'-\varphi_1'},\qquad
 \symdef{log}{Y}=\log\frac{-\varphi_1'}{\varphi_2'} .
\end{equation}
The determinant also occurs in graph quotient comparisons,
for instance in~\cite[Appendix~A, Lemmas~19--20]{DK}.
Dividing by the angular derivative difference gives
$X(R)=c/A(R)$, while $Y(R)=0$, by~\eqref{expand}.
We denote by $\symdef{meanlog}{L}(s,t)=\int_0^1 s^\alpha t^{1-\alpha}\,d\alpha$
the logarithmic mean of $s,t>0$. Let
\[
 \symdef{lambda}{\lambda}=\frac{L(-\varphi_1',\varphi_2')}{\varphi_2'-\varphi_1'},
 \qquad
 \symdef{N}{N}=L(1+(g_1')^2,1+(g_2')^2).
\]
Since $s-t=L(s,t)\log(s/t)$, we have
$\lambda Y=-(\varphi_1'+\varphi_2')/(\varphi_2'-\varphi_1')$.
Moreover,
\[
 2(g_2g_1'-g_1g_2')=Dw'-wD',\qquad
 \varphi_2'-\varphi_1'=Aw'+w/2.
\]
Using $\varphi_1'+\varphi_2'=-AD'-D/2$ to eliminate the sum
of the angular derivatives gives
\begin{align}
 g_1+g_2&=2AX+w\lambda Y,\qquad
 -(g_1'+g_2')=X-w'\lambda Y,\label{recover}\\
 -(\varphi_1'+\varphi_2')&=(\varphi_2'-\varphi_1')\lambda Y .
 \label{angles}
\end{align}
The integral defining $L$ also covers equality of the arguments.
In particular $\lambda$ is defined even if $Y=0$.

\subsection{The integral equations}
We derive a single iteration for $X$. All coefficients below are fixed
along the two graphs. First, differentiation of~\eqref{ode} gives
\[
 \varphi_i''=\frac{n-1}{r^2}g_i'-A g_i'' .
\]
In differentiating the determinant in~\eqref{XY}, use
$AX-g_2=w\varphi_2'/(\varphi_2'-\varphi_1')$ and
$g_1-AX=-w\varphi_1'/(\varphi_2'-\varphi_1')$.
For the equations of $X$ and $Y$, respectively, we define
\[
 \symdef{B}{B_X}=\frac{w(-\varphi_1')\varphi_2'}{(\varphi_2'-\varphi_1')^2},
 \qquad
 \symdef{C}{B_Y}=\frac{(n-1)(\varphi_2'-\varphi_1')}{2r^2(-\varphi_1')\varphi_2'}.
\]
Both coefficients are positive. We obtain
\begin{align}
 X'&=\frac{(n-1)w'}{r^2(\varphi_2'-\varphi_1')}X
       +B_X\big((g_1')^2-(g_2')^2\big),\label{xd}\\
 Y'&=B_Y X-A\big((g_1')^2-(g_2')^2\big).\label{yd}
\end{align}
For~\eqref{yd}, subtract $\varphi_i''/\varphi_i'$ and use~\eqref{ode}
in the numerator. In~\eqref{xd} the last difference is
$-w'X+(w')^2\lambda Y$ by~\eqref{recover}.

The graph equation gives
\[
 \left(\frac{g_i^2}{4}+\frac12\log(1+(g_i')^2)\right)'=-A(g_i')^2 .
\]
Subtract the identities for the two graphs before integrating
\eqref{yd}. By \eqref{expand}, $(g_1')^2-(g_2')^2=w'D'=O((r-R)^{-1/2})$
and the ratio of the squared slopes tends to one. The difference
is therefore integrable at $R$, and we obtain
\begin{equation}\label{logratio}
 Y(r)=\int_R^r B_Y X\,ds+\frac{w(g_1+g_2)}4+
              \frac12\log\frac{1+(g_1')^2}{1+(g_2')^2}.
\end{equation}
Here the last two terms on the right hand side give
$\log(W_2/W_1)$. Consequently
\[
 \log\frac{-\varphi_1'W_1}{\varphi_2'W_2}=\int_R^r B_Y X\,ds .
\]
This explains the relation between the present comparison and the
one in Section~\ref{weightedsection}. Also
$\lambda Y=\tanh(Y/2)$, so that one can use the normalized
difference of the angular derivatives in place of their logarithmic
ratio.

Multiplying the logarithm in the last term of \eqref{logratio} by
$N$ gives $(g_1')^2-(g_2')^2$. Substituting~\eqref{logratio} and~\eqref{recover}
into~\eqref{yd} yields
\begin{equation}\label{positive}
 Y'+AN\left(2-\frac{w^2\lambda}{2}\right)Y
 =(B_Y+A^2Nw)X+2AN\int_R^r B_Y X\,ds .
\end{equation}
In particular the right side is nonnegative for $X\ge0$.
No sign condition on the coefficient of $Y$ is needed.

For a continuous trial function $X$, denote the solution of
\eqref{positive} with $Y(R)=0$ by $\symdef{YX}{Y[X]}$. Explicitly,
\begin{align}
 Y[X](r)={}&\int_R^r \exp\left[-\int_s^r
 AN\left(2-\frac{w^2\lambda}{2}\right)dt\right]\notag\\
 &\quad\cdot\left[(B_Y+A^2Nw)(s)X(s)+
 2A(s)N(s)\int_R^s B_Y(t)X(t)\,dt\right]ds .\label{YX}
\end{align}
All coefficients in this formula are evaluated on the original graphs.
The singular boundary term vanishes, as verified below.
Only $X$ will be updated. The formula for $Y[X]$ involves no
previous approximation to $Y$.

\subsection{Successive approximations}
After substitution of~\eqref{recover} in~\eqref{xd}, the integrating
factor is $1/\symdef{E}{E_X}$, where
\[
 E_X(r)=\exp\int_R^r\left[
 \frac{(n-1)w'}{s^2(\varphi_2'-\varphi_1')}-B_X w'\right]ds .
\]
Thus $E_X$ solves the homogeneous equation for $X$ and $E_X(R)=1$.
Let $\symdef{xiter}{X_0}=cE_X/A(R)$. For $\symdef{j}{j}\ge0$ define
\begin{equation}\label{update}
 \bm{X_{j+1}}(r)=\frac{cE_X(r)}{A(R)}
 +\int_R^r\frac{E_X(r)}{E_X(s)} B_X(s)w'(s)^2\lambda(s)Y[X_j](s)\,ds .
\end{equation}
The square in~\eqref{update} permits any change of sign of $w'$.

We shall use the usual method of successive approximations for a
Volterra integral equation. See, for instance,
\cite[Section~1.2]{Brunner}. Since the initial slopes are infinite,
we give the kernel estimates at $R$.
By~\eqref{expand}, $w=O(\sqrt{r-R})$, $w'=O((r-R)^{-1/2})$ and
$-\varphi_1',\varphi_2'\mathrel{\symdef{sim}{\sim}}\sqrt{A(R)/(2(r-R))}$. Hence
\[
 B_X,B_Y=O(\sqrt{r-R}),\qquad \lambda\longrightarrow\tfrac12,\qquad
 AN\left(2-\frac{w^2\lambda}{2}\right)=\frac1{r-R}
                       +O((r-R)^{-1/2}).
\]
Thus $E_X$ and $1/E_X$ are bounded. The exponential in~\eqref{YX}
is at most a constant times $(s-R)/(r-R)$, since the remainder
$O((r-R)^{-1/2})$ in the exponent's integrand is integrable.
In the estimates below $\symdef{K}{K}$ denotes a positive constant which may change from line to line.
If we start the integration at $R+\symdef{delta}{\delta}$, the initial term is
bounded by $K\delta |Y(R+\delta)|/(r-R)$ and tends to zero for
each $r>R$. Consequently,
\[
 |Y[X](r)|\le \frac K{r-R}\int_R^r\sqrt{s-R}\,|X(s)|\,ds .
\]
Indeed the part containing the inner integral is bounded by
\[
 \frac K{r-R}\int_R^r(r-s)\sqrt{s-R}\,|X(s)|\,ds.
\]
In particular $Y[X](r)=O(\sqrt{r-R})$ for bounded $X$.
Since $B_X(w')^2\lambda=O((r-R)^{-1/2})$ and
\[
 \int_R^r\frac{1}{(t-R)^{3/2}}\int_R^t\sqrt{s-R}\,|X(s)|\,ds\,dt
 =2\int_R^r\left(1-\sqrt{\frac{s-R}{r-R}}\right)|X(s)|\,ds,
\]
the linear part of~\eqref{update} has a bounded nonnegative kernel.
We spell out the convergence argument, which we shall use several
times. If a linear integral operator $\symdef{Toper}{\mathcal T}$ on $\symdef{space}{C[R,\tau]}$ satisfies
$|(\mathcal T f)(r)|\le K\int_R^r |f(s)|\,ds$, induction gives
\[
 |(\mathcal T^j f)(r)|\le\|f\|_\infty\frac{K^j(r-R)^j}{j!}.
\]
Here $\symdef{sup}{\|\cdot\|_\infty}$ is the supremum norm on the interval under consideration.
Thus $\sum_{j=0}^\infty\mathcal T^j X_0$ converges uniformly.
It is the unique continuous solution of $X=X_0+\mathcal T X$,
since the difference of two solutions is unchanged by every
power of $\mathcal T$. For \eqref{update} the partial sums are
exactly $X_j$. The functions in \eqref{XY} satisfy the integral
equations by \eqref{xd} and \eqref{YX}, so the limit equals the
given determinant quotient. For systems we use the sum of absolute
values of the components in the same argument.

\begin{remark}
One can also approximate $X$ and $Y$ simultaneously. Denote the
successive approximations in this case by
$\symdef{coupled}{\widetilde X_j}$ and $\bm{\widetilde Y_j}$.
Let $\widetilde X_0=X_0$ and $\widetilde Y_0=0$.
Define $\widetilde X_{j+1}$ by replacing $Y[X_j]$ in~\eqref{update}
by $\widetilde Y_j$, and let

\begin{align*}
 \widetilde Y_{j+1}(r)={}&\int_R^r B_Y \widetilde X_j\,ds\\
 &+\frac12\int_R^r e^{-\int_s^r2AN\,dt}
          \big[ANw(2A\widetilde X_j+w\lambda \widetilde Y_j)\big](s)\,ds .
\end{align*}
Indeed, by \eqref{yd} and \eqref{logratio}, subtracting
$\int_R^r B_Y X\,ds$ from $Y$ gives a function whose derivative plus
$2AN$ times itself is $ANwD/2$. This gives the second integral.
Each kernel is nonnegative and bounded by $K/\sqrt{s-R}$.
The norm of the $j$th power of the resulting linear operator is at most
$(2K\sqrt{\tau-R})^j/j!$ after increasing $K$. Thus both iterations
converge to the same pair. In particular, the first nonzero lower
bound for $Y$ is proportional to $c$ when $c>0$.
\end{remark}

\begin{proof}[Second proof of Theorem~\ref{symmetry}]
Returning to~\eqref{update}, for $c>0$ we have $X\ge X_j\ge X_0>0$ and $Y\ge Y[X_0]>0$ on $(R,\tau]$.
Consequently
\begin{equation}\label{strict}
 g_1+g_2\ge 2AX_0+w\lambda Y[X_0]>0,\qquad g_1'+g_2'<0 .
\end{equation}
The lower bound stays positive at $\tau$, where $A=0$.
For the slope sign, integrate~\eqref{angles} from
$\varphi_1(R+)+\varphi_2(R+)=0$ and use the oddness and strict
increase of $\arctan$. For $c<0$ both signs reverse by reflection.
For $c=0$ the iteration vanishes.

At the physical radius $r_0$ the sums $g_1+g_2$ agree from the two
ends, while their derivatives in the two signed coordinates are
opposite. By~\eqref{strict} the two starting displacements must both
vanish. Thus $g_1=-g_2$ throughout and reflection preserves each
ordered graph. Lemma~\ref{count} now gives the assertion about $u_i'$.
\end{proof}

\begin{proposition}\label{oneside}
Let $0<R<r_0$ or $R<-r_0$, and let $\tau=r_0$ or $-r_0$,
respectively. Let $u$ be a local solution of \eqref{ode} with
$u(c)=R$ and $u'(c)=0$ in the signed coordinate. Both inverse branches
with $g_1'(R+)=+\infty$ and $g_2'(R+)=-\infty$ extend to $\tau$.
If $c>0$, then
\[
 0<g_1+g_2<2c,\qquad g_1'+g_2'<0,\qquad
 \varphi_1'+\varphi_2'<0\qquad (R<r\le\tau).
\]
If $c<0$, then $2c<g_1+g_2<0$ and both derivative sums are positive.
If $c=0$, then $g_1=-g_2$.
\end{proposition}
\begin{proof}
The expansion \eqref{expand} holds for these initial data.
For each $i$, $(g_i^2/4+\log(1+(g_i')^2)/2)'=-A(g_i')^2\le0$.
Starting at any regular $r>R$, this estimate bounds $|g_i|$ and $|g_i'|$ up to
$\tau$, so both graphs extend to $r=\tau$.
Reflection $(g_1,g_2)\mapsto(-g_2,-g_1)$ changes $c$ to $-c$,
and uniqueness proves the assertion for $c=0$. Assume $c>0$.
Near $R$ we have $\varphi_1'<0<\varphi_2'$ by \eqref{expand}.
We claim that $\varphi_1'<0$ throughout. At a first zero with
$g_1'\geq0$, the preceding decrease of $g_1'$ gives $g_1\geq c>0$,
contrary to \eqref{iterangles}. At a first zero with $g_1'<0$,
\eqref{iterweighted} gives $\varphi_1''<0$, also impossible.

At a first zero of $\varphi_2'$ we have
$\varphi_2''=(n-1)g_2'/r^2\leq0$. Equality would imply $g_2=g_2'=0$
and hence $g_2\equiv0$. Thus $g_2'<0$ and $\varphi_2'$ crosses
downwards. While $\varphi_2'<0$, we have $g_2''<0$, so $g_2'$ stays
negative and \eqref{iterweighted} precludes a return to zero.
Let $\symdef{first}{T}$ be this first zero, or $\tau$ if there is none.

Write $w=g_1-g_2$ for the chord length. On $(R,T]$,
\[
 \varphi_2'-\varphi_1'=\frac{w}{2}+Aw'>0 .
\]
Hence $w>0$ there, since at a first zero of $w$ we would have
$w'\le0$. On every closed interval $[R,r]$ for which $\varphi_2'>0$ on
$(R,r]$, the above iteration gives $Y>0$ to the right of $R$.
Thus $\varphi_1'+\varphi_2'<0$. If $\varphi_2'$ vanishes, this last
inequality persists from its first zero up to $\tau$ by the preceding
argument. We only use the logarithm before that zero. Integration
now gives $\varphi_1+\varphi_2<0$ and hence $D'<0$. Finally,
\[
 0<-2(\varphi_1'+\varphi_2')-2AD'=D<2c.\qedhere
\]
\end{proof}

\section{A third proof of symmetry by comparing the slopes}\label{pairedsection}

In \cite[Remark~4.4]{PengU}, successive upper and lower bounds for
a solution and its derivative were used in dimension two. We apply
the same integral equations to both inverse functions. As in
Section~\ref{iterationsection}, take $(R,\tau)=(a,r_0)$ or
$(-b,-r_0)$. Then \eqref{ode} gives
\begin{equation}\label{pbranch}
\begin{aligned}
 g_i(r)&=c+\int_R^r\tan\varphi_i\,ds,\\
 \rho(r)\sin\varphi_i(r)&=(-1)^{i+1}\rho(R)
           -\frac12\int_R^r\rho g_i\cos\varphi_i\,ds .
\end{aligned}
\end{equation}
The initial terms in the two equations for the normalized slopes
cancel on addition. If $c$ is small, separate estimates of $g_1$
and $-g_2$ may fail to distinguish them after any prescribed number
of steps. We discuss this point in Appendix~\ref{original}.
Here we first add the products
$g_i'W_i=\rho e^{-g_i^2/4}\sin\varphi_i$ and then iterate.

\subsection{An equation for the sum of the weighted slopes}
We use only $w=g_1-g_2>0$ and the endpoint conditions. As before,
let $D=g_1+g_2$. We denote by $\symdef{slope}{J}$ the negative of twice the
weighted mean of the slopes. Thus
\begin{equation}\label{pj}
 J=-\frac{2(g_1'W_1+g_2'W_2)}{W_1+W_2}.
\end{equation}
By \eqref{symZ} and \eqref{pj},
\begin{equation}\label{pd}
 D=2AJ+\frac{4Z}{W_1+W_2}+w\frac{W_2-W_1}{W_1+W_2},\qquad
 D'=-J+w'\frac{W_2-W_1}{W_1+W_2}.
\end{equation}
For positive functions we write $f\mathrel{\symdef{compare}{\asymp}}k$ if
$f/k$ is bounded above and bounded away from zero in the indicated limit.
As $r\downarrow R$, \eqref{expand} gives $W_i\asymp\sqrt{r-R}$, $W_2/W_1\to1$ and
$g_1'W_1+g_2'W_2=O(\sqrt{r-R})$. It follows from
\eqref{symZprime} and $Z(R)=0$ that $Z=O((r-R)^{3/2})$.
In particular \eqref{pd} yields
\[
 J(R)=c/A(R),\qquad D(R)=2c .
\]

For continuous trial functions $\symdef{trial}{f},\bm{k}$ on $[R,\tau]$ define
\begin{equation}\label{pop}
 \begin{aligned}
 \symdef{Ztrial}{Z[f]}(r)&=\int_R^r\frac{n-1}{2s^2}(W_1+W_2)f\,ds,\\
 \symdef{Dtrial}{\Delta_W[k]}(r)&=\frac{\displaystyle\int_R^r
 A\rho^2 L(e^{-g_1^2/2},e^{-g_2^2/2})wk\,ds}{(W_1(r)+W_2(r))^2}.
 \end{aligned}
\end{equation}
Here $L$ is the logarithmic mean in Section~\ref{iterationsection}.
For the actual functions $J,D$, equations~\eqref{symZprime} and~\eqref{symWi}
and the identity $g_1^2-g_2^2=wD$ give
\[
 Z[J]=Z,\qquad \symdef{relative}{\Delta_W}=\Delta_W[D]=\frac{W_2-W_1}{W_1+W_2}.
\]

By \eqref{logW} and \eqref{symgWi},
\[
 J'=\frac{\sum_{i=1}^2(1+(g_i')^2)W_i(g_i-AJ)}{W_1+W_2}.
\]
The two values $g_i-AJ$ have weighted mean $2Z/(W_1+W_2)$ and
difference $w$. Subtracting this mean leaves the term
$wW_1W_2((g_1')^2-(g_2')^2)/(W_1+W_2)^2$.
Use $(g_1')^2-(g_2')^2=w'D'$ and \eqref{pd} to obtain
\begin{equation}\label{pode}
 \begin{aligned}
 J'+\frac{ww'W_1W_2}{(W_1+W_2)^2}J
  &=\frac{2\sum_{i=1}^2(1+(g_i')^2)W_i}{(W_1+W_2)^2}Z[J]\\
  &\quad+\frac{w(w')^2W_1W_2}{(W_1+W_2)^2}\Delta_W[D].
 \end{aligned}
\end{equation}
Since only $(w')^2$ occurs on the right, no subdivision according
to the signs of the slopes is necessary.

\subsection{Estimates of the successive approximations}
Suppose $c>0$.
Write $\symdef{right}{\mathcal I[J,D]}$ for the right side of \eqref{pode} and denote by $\symdef{EJ}{E_J}$ the homogeneous solution normalized by $E_J(R)=1$. Thus
\[
 E_J(r)=\exp\left(-\int_R^r\frac{ww'W_1W_2}{(W_1+W_2)^2}\,ds\right).
\]
Keep all coefficients fixed along the given graphs. Starting with
$\symdef{jd}{J_{-1}}=\bm{D_{-1}}=0$, define for $j\ge0$
\begin{equation}\label{pupdate}
 \begin{aligned}
 \bm{J_j}(r)&=\frac{cE_J(r)}{A(R)}
   +\int_R^r\frac{E_J(r)}{E_J(s)}
     \mathcal I[J_{j-1},D_{j-1}](s)\,ds,\\
 \bm{D_j}&=2AJ_j+\frac{4Z[J_j]}{W_1+W_2}+w\Delta_W[D_{j-1}].
 \end{aligned}
\end{equation}
The use of the new $J_j$ in the second line gives a strictly positive
lower bound even at $\tau$, where $A=0$.

By \eqref{expand}, $ww'$ is bounded, so both $E_J$ and $1/E_J$
are bounded. For continuous functions $f,k$ on $[R,\tau]$,
\eqref{pop} gives
\[
 |Z[f](r)|+(r-R)|\Delta_W[k](r)|
 \le K\int_R^r\sqrt{s-R}\big(|f(s)|+|k(s)|\big)\,ds .
\]
The coefficients of $Z$ and $\Delta_W$ in \eqref{pode} are
$O((r-R)^{-3/2})$ and $O((r-R)^{-1/2})$. Consequently, as in
Section~\ref{iterationsection}, changing the order of integration
bounds the linear part of the first equation in \eqref{pupdate} by
\[
 2K\int_R^r \left(1-\sqrt{\frac{s-R}{r-R}}\right)
           \big(|f(s)|+|k(s)|\big)\,ds .
\]
In the second equation the term containing $\Delta_W[k]$ is bounded
by $K\int_R^r |k(s)|\,ds$, since $\sqrt{s-R}\le\sqrt{r-R}$.
The term $Z[J_j]/(W_1+W_2)$ satisfies the analogous estimate
with $J_j$ in place of $k$. Substituting the first equation therefore
gives a bounded nonnegative kernel for the pair. The actual
$(J,D)$ solves the resulting equations by \eqref{pd} and
\eqref{pode}, with the initial values computed above. The first
pair has norm at most $Kc$, so the tail of the series gives
\begin{equation}\label{pairerror}
 |J-J_j|+|D-D_j|\le Kc\,e^{K(r-R)}
                          \frac{[K(r-R)]^{j+1}}{(j+1)!}.
\end{equation}
Here and in the other iterations the constants may depend on the
given pair of graphs. In particular these are comparisons along
solutions of \eqref{ode}. The coefficients are kept fixed throughout
the iteration.

\begin{proof}[Third proof of Theorem~\ref{symmetry}]
For $c>0$ we have $J\ge J_j\ge J_0=cE_J/A(R)>0$ and
\begin{equation}\label{plower}
 D\ge D_j\ge D_0=\frac{c}{A(R)}
 \left(2AE_J+\frac{4Z[E_J]}{W_1+W_2}\right)>0 .
\end{equation}
The last term is positive for every $r>R$ since $n\ge2$.
For $c<0$ both $J$ and $D$ are negative by reflection. If $c=0$,
they vanish identically. At $|r|=r_0$ the two values of $D$ agree
and those of $J$ are opposite. Hence both initial values of $c$
must vanish. This proves the theorem.
\end{proof}

\begin{remark}
By \eqref{limit} and \eqref{pairerror}, each $D_j$ with $j\ge1$
has the right derivative $-c/(3A(R))$ at $R$. For $c>0$ the actual
sum satisfies $D'<0$ on $(R,\tau]$. Indeed, \eqref{limit} gives
$D'<0$ and hence $\varphi_1+\varphi_2<0$ near $R$. If the angle sum
first returned to zero, we would have $D'=0$ there and
$(\varphi_1+\varphi_2)'=-D/2<0$, a contradiction.
\end{remark}

\section{Comparison at equal distances from the origin}\label{distsection}

We now start again with $u_1$ and $u_2$ on $(x_-,x_+)$. In this
section we do not need to know the number of horizontal points of
either graph in order to prove symmetry. We use the comparison of
points at the same distance from the origin introduced in
\cite[Lemmas~2.4--2.6]{PW}. We shall see that the iteration in
Section~\ref{pairedsection} also applies to this comparison.

\subsection{The distance from the origin}
We denote the distance from the origin by $\symdef{dist}{\mathcal R}=\sqrt{x^2+r^2}$.
Thus $r$ measures distance from the axis of rotation and $\mathcal R$
is the radius of a circle centered at the origin. By~\eqref{squared},
\[
 (x^2+u_i^2)''=(1+(u_i')^2)(2n-F_i).
\]
The derivatives $2x+2u_i u_i'$ have opposite signs at the two
ends of each graph by \eqref{ends}. It follows from
Lemma~\ref{upper} that $\mathcal R$ has
exactly one minimum on the lower graph and exactly one maximum on
the upper graph. Both are nondegenerate. At either common endpoint
the arclength derivative of $\mathcal R^2$ is $\pm2r\ne0$.

Choose the parameter $\symdef{logd}{t}$ to increase away from the initial extremum. In the two cases let
\[
  t=\begin{cases}
     \log \mathcal R &\text{from the minimum},\\
     -\log \mathcal R &\text{from the maximum},
    \end{cases}
 \qquad
 \symdef{Astar}{A_*}(t)=
    \begin{cases}
     n-e^{2t}/2 &\text{from the minimum},\\
     e^{-2t}/2-n &\text{from the maximum}.
    \end{cases}
\]
Denote the initial value of $t$ by $\symdef{tzero}{t_0}$ and write
$\symdef{alpha}{\alpha}=\arctan(x/r)$. In the rest of this section
primes denote differentiation with respect to $t$. A dot still
denotes differentiation with respect to arclength.

In the $(x,r)$ plane the length density is
$r^{n-1}e^{-(x^2+r^2)/4}$. Its logarithmic gradient dotted with
$(-\sin\theta,\cos\theta)$ is exactly $\dot\theta$ in \eqref{arc}.
Thus $\Gamma$ is stationary for the weighted length. Substitution
of $x=\mathcal R\sin\alpha$, $r=\mathcal R\cos\alpha$ gives the length element
\[
 \mathcal R^n e^{-\mathcal R^2/4}\cos^{n-1}\alpha\,\sqrt{dt^2+d\alpha^2},
\]
and the Euler--Lagrange equation for $\alpha=\alpha(t)$ is
\begin{equation}\label{polar}
 \frac{\alpha''}{1+(\alpha')^2}=-A_*\alpha'-(n-1)\tan\alpha .
\end{equation}
See \cite[(2.6)]{PW}. The inverse equation is
\[
 \frac{d^2t/d\alpha^2}{1+(dt/d\alpha)^2}
       = A_*(t)+(n-1)\tan\alpha\,\frac{dt}{d\alpha}.
\]
At either starting point $dt/d\alpha=0$ and $t$ has a nondegenerate
minimum.
It follows that $A_*(t_0)>0$ in both cases. In particular
$\symdef{dends}{\mathcal R_{\min}}<\sqrt{2n}<\bm{\mathcal R_{\max}}$.

Consider the two arcs from either extremum to the circle $\mathcal R=\sqrt{2n}$.
We denote the terminal value of $t$ by $\symdef{tone}{t_1}$. Thus $A_*>0$ on
$[t_0,t_1)$ and $A_*(t_1)=0$. For $t_0<t\le t_1$ label the two points on the circle
of radius $\mathcal R(t)$ by their abscissae $\symdef{parcs}{x_1}(t)>\bm{x_2}(t)$
and denote their angles by $\bm{\alpha_i}(t)$. The normalized abscissae are
\[
 \symdef{G}{G_i}(t)=\frac{x_i(t)}{\mathcal R(t)}=\sin\alpha_i(t),\qquad i=1,2.
\]
Then $G_1>G_2$ on $(t_0,t_1]$. The indices here order the abscissae
on each circle, independently of the ordering of $u_1,u_2$ by height.

\subsection{The iteration at equal distances}
The iteration is the analogue of that in Section~\ref{pairedsection},
with the normalized abscissae $G_i$ in place of $g_i$.
A star distinguishes the initial displacement and the coefficients
in these polar coordinates. We write
\[
 \symdef{pc}{c_*}=G_1(t_0)=G_2(t_0),\qquad \symdef{pw}{w}=G_1-G_2,\qquad \bm{D}=G_1+G_2 .
\]
Here $c_*$ is the initial $x$-coordinate divided by $\mathcal R(t_0)$. The weights are given by
\[
 \symdef{plam}{\lambda_i}=1+(\alpha_i')^2,\qquad
 \symdef{pweight}{W_i}=\frac{\mathcal R^ne^{-\mathcal R^2/4}(1-G_i^2)^{(n-1)/2}}{\sqrt{\lambda_i}},
 \qquad \symdef{pws}{W_{\rm tot}}=W_1+W_2 .
\]
Since $|\dot{\mathcal R}|=1/\sqrt{\lambda_i}$ on the $i$th arc,
we now multiply the length density by
$\mathcal R|\dot{\mathcal R}|=|x\dot x+r\dot r|$ in place of
$|\dot r|$ in Section~\ref{weightedsection}.
In the notation of Perdomo and Wei~\cite[(2.7) and the proof of Lemma~2.6]{PW},
these weights are $\Omega e^{-E_f}$ and $\Omega e^{-E_h}$.
A direct computation using \eqref{polar} gives
\begin{equation}\label{polarweight}
 W_i'=A_*\lambda_i W_i,\qquad
 (W_iG_i')'=-(n\lambda_i-1)W_iG_i .
\end{equation}
As in Section~\ref{pairedsection}, $\symdef{pJ}{J}$ is the negative of twice the
weighted mean of the derivatives and $\symdef{pdif}{\Delta_W}$ is the relative
difference of the weights. More precisely,
\[
 J=-\frac{2}{W_{\rm tot}}\sum_{i=1}^2 W_iG_i',\qquad
 \symdef{pZ}{Z}=\sum_{i=1}^2 W_i(nG_i+A_*G_i'),\qquad
 \Delta_W=\frac{W_2-W_1}{W_{\rm tot}}.
\]
It is easy to see that
\begin{equation}\label{polarsum}
 D=\frac{A_*J+2Z/W_{\rm tot}}{n}+w\Delta_W,\qquad D'=-J+w'\Delta_W .
\end{equation}
In view of $A_*'=-\mathcal R^2$ and $A_*^2/n-A_*'-n=\mathcal R^4/(4n)$,
differentiating and using \eqref{polarweight}, we obtain
\begin{equation}\label{polarZ}
 Z'-\frac{A_*}{n}Z=\frac{\mathcal R^4}{8n}W_{\rm tot}J,\qquad
 (W_{\rm tot}^2\Delta_W)'=2A_*\symdef{pL}{L_*}wD ,
\end{equation}
where
\[
 L_*=\frac{\lambda_2W_2^2-\lambda_1W_1^2}{G_1^2-G_2^2}.
\]
Since $|G_i|<1$, the function $y\mapsto \mathcal R^{2n}e^{-\mathcal R^2/2}(1-y)^{n-1}$
has strictly negative derivative between $G_1^2$ and $G_2^2$.
Thus $L_*>0$. When $G_1^2=G_2^2$, we use its continuous extension
\[
 L_*=(n-1)\mathcal R^{2n}e^{-\mathcal R^2/2}(1-G_1^2)^{n-2}.
\]
The first
equation in \eqref{polarZ} corresponds to \cite[(2.8)]{PW}.

Differentiating $J$ and separating the weighted mean of $G_1,G_2$
as in Section~\ref{pairedsection}, we have
\[
 J'+\frac{A_*}{n}J
 =\frac{2\sum_i(n\lambda_i-1)W_i}{nW_{\rm tot}^2}Z
      +\frac{2nW_1W_2w}{W_{\rm tot}^2}(\lambda_1-\lambda_2).
\]
Since $(G_i')^2=(1-G_i^2)(\lambda_i-1)$,
\[
 (2-G_1^2-G_2^2)(\lambda_1-\lambda_2)
 =2w'D'+(\lambda_1+\lambda_2-2)wD .
\]
Let $\symdef{pB}{B_*}=2nW_1W_2w/[W_{\rm tot}^2(2-G_1^2-G_2^2)]$. Using
\eqref{polarsum}, we obtain
\begin{equation}\label{polarJ}
 \begin{aligned}
 J'+\left(\frac{A_*}{n}+2B_*w'\right)J
 &=\frac{2\sum_i(n\lambda_i-1)W_i}{nW_{\rm tot}^2}Z\\
 &\quad+B_*\big[2(w')^2\Delta_W+(\lambda_1+\lambda_2-2)wD\big].
 \end{aligned}
\end{equation}

At the initial point $\alpha$ is a regular local coordinate and
$\cos\alpha>0$. Since $t$ has a nondegenerate minimum there, the
two arcs are smooth in $\sqrt{t-t_0}$ and
\[
 G_i=c_*+(-1)^{i+1}\symdef{leading}{C_0}\sqrt{t-t_0}+O(t-t_0),\qquad
 W_i=\bm{C_1}\sqrt{t-t_0}+O(t-t_0)
\]
for some $C_0,C_1>0$. Hence the leading terms of $W_iG_i'$ cancel,
$J$ is bounded and $Z(t_0)=0$. Equations \eqref{polarZ} and
\eqref{polarsum} give
\[
 Z=O((t-t_0)^{3/2}),\quad \Delta_W=O(\sqrt{t-t_0}),\qquad
 D(t_0)=2c_*,\quad J(t_0)=\frac{2nc_*}{A_*(t_0)}.
\]

Let $\symdef{pops}{Z[f]}$ and $\bm{\Delta_W[k]}$ denote the integrals obtained from
\eqref{polarZ} with zero initial values for $Z$ and $W_{\rm tot}^2\Delta_W$.
For trial functions $f,k$ the formulas are
\[
 Z[f](t)=\int_{t_0}^t e^{\int_s^t A_*/n\,du}
     \frac{\mathcal R(s)^4W_{\rm tot}(s)f(s)}{8n}\,ds,\qquad
 \Delta_W[k](t)=\frac{2}{W_{\rm tot}(t)^2}\int_{t_0}^t A_*L_*wk\,ds .
\]
For the given arcs, $Z[J]=Z$ and $\Delta_W[D]=\Delta_W$.
Denote the right-hand side of~\eqref{polarJ} with $Z[J]$ and $\Delta_W[D]$ in place of $Z$ and $\Delta_W$
by $\symdef{pI}{\mathcal I[J,D]}$ and let
\[
 \symdef{pE}{E_{J,*}}(t)=\exp\left[-\int_{t_0}^t\left(\frac{A_*}{n}+2B_*w'\right)ds\right].
\]
Starting with $\symdef{piter}{J_{-1}}=\bm{D_{-1}}=0$, define for $j\ge0$
\begin{equation}\label{polarupdate}
 \begin{aligned}
 \bm{J_j}(t)&=\frac{2nc_*}{A_*(t_0)}E_{J,*}(t)+\int_{t_0}^t
 \frac{E_{J,*}(t)}{E_{J,*}(s)}\,\mathcal I[J_{j-1},D_{j-1}](s)\,ds,\\
 \bm{D_j}&=\frac{A_*J_j+2Z[J_j]/W_{\rm tot}}{n}+w\Delta_W[D_{j-1}] .
 \end{aligned}
\end{equation}
The actual pair satisfies the fixed point equations by
\eqref{polarsum}--\eqref{polarJ} and the initial limits. Here
$B_*=O(\sqrt{t-t_0})$ and $w'=O((t-t_0)^{-1/2})$.
The coefficients of $Z$ and $\Delta_W$ have the same orders as
in \eqref{pode}, and $B_*(\lambda_1+\lambda_2-2)w=O(1)$.
Also $|Z[J]|+(t-t_0)|\Delta_W[D]|$ is bounded by
\[
 K\int_{t_0}^t \sqrt{s-t_0}(|J(s)|+|D(s)|)\,ds.
\]
Hence the linear part of each update is bounded in absolute value
by $K\int_{t_0}^t(|J|+|D|)\,ds$, including the term containing $D$
directly in \eqref{polarJ}. We obtain \eqref{pairerror} with $|c_*|$
and $t-t_0$ in place of $c$ and $r-R$, respectively. In particular
the approximations converge uniformly to $(J,D)$.

\begin{proof}[Fourth proof of Theorem~\ref{symmetry}]
Suppose $c_*>0$. All the coefficients on the right of \eqref{polarJ}
are nonnegative. It follows that
\[
 J\ge J_0=\frac{2nc_*}{A_*(t_0)}E_{J,*}>0,\qquad
 D\ge D_0=\frac{2c_*}{A_*(t_0)}
          \left(A_*E_{J,*}+\frac{2Z[E_{J,*}]}{W_{\rm tot}}\right)>0 .
\]
At $t=t_1$ the last term is strictly positive by \eqref{polarZ}.
The assertions for $c_*<0$ and $c_*=0$ follow as before. On the circle
$\mathcal R=\sqrt{2n}$ the values of $D$ coincide and the values of $J$ are
opposite, since the two parameters are $\log \mathcal R$ and $-\log \mathcal R$.
Consequently $c_*=0$ at both ends and $G_1=-G_2$ everywhere.
This proves symmetry before counting the horizontal points of $u_i$.
It follows that $u_i'(0)=0$. By Lemma~\ref{count}, these are the
only horizontal points.
\end{proof}

\section{An iteration for the sum of the two inverse functions}\label{directsection}

For the last proof we use Lemma~\ref{count} and an estimate of
$x_+-x_-$. No sign condition on $u_i''$ will be used. We return to the signed coordinate $r$ in
Section~\ref{iterationsection}, with $c=g_1(R)=g_2(R)$, $w=g_1-g_2$ and $D=g_1+g_2$.
Below, primes in the width estimate refer to $x$ and those in the
iteration refer to $r$.
We use the integral representation in the second proof of the Sturm
comparison theorem in~\cite[Section~3.1, Lemma~9]{PengC}.
That proof was motivated by the integral method of Kleene and
M{\o}ller~\cite[Proposition~1]{KM}. Here the initial point is singular.

\begin{lemma}\label{width}
We have $x_+-x_-\le\sqrt{37}/2$.
\end{lemma}
The stronger bound $x_+-x_-<151/50$ is in Figueiredo~\cite[Lemma~5.10]{Fig}.
We include a direct calculation of the weaker estimate we need.
It uses the squared radii of Duan~\cite[(6), Proposition~4]{Duan}
and the Gaussian factor of~\cite[Lemma~5.10]{Fig}.

\begin{proof}
By Lemma~\ref{upper} and \eqref{squared}, subtracting the equations
for $u_1^2$ and $u_2^2$ and multiplying by $e^{-x^2/8}$ gives
\[
 [e^{-x^2/8}(u_2^2-u_1^2)]''
   +\left(\frac54-\frac{x^2}{16}\right)e^{-x^2/8}(u_2^2-u_1^2)\le0 .
\] If $x_+-x_->\sqrt{37}/2$,
take a compact subinterval $[\symdef{widthint}{\alpha},\bm{\beta}]$ of length
$\symdef{length}{\ell}=\sqrt{37}/2$ containing $0$. With $\symdef{test}{q}=(x-\alpha)(\beta-x)$,
expand the square of $q'-q[(\log(u_2^2-u_1^2))'-x/4]$
and integrate by parts. The preceding inequality gives
\[
 \frac54\le
 \frac{\int_\alpha^\beta((q')^2+x^2q^2/16)\,dx}{\int_\alpha^\beta q^2\,dx}
 =\frac{10}{\ell^2}+\frac{(\alpha+\beta)^2}{64}+\frac{\ell^2}{448}
 \le\frac{40}{37}+\frac{37}{224}<\frac54 .
\]
\end{proof}
In particular $w^2\le37/4$ on either signed interval.

\subsection{A comparison function}
Adding the two graph equations after clearing denominators gives
$\symdef{P}{\mathcal P} D=0$, where
\begin{equation}\label{direct}
 \mathcal P f=f''+Af'+\frac f2
    +\frac{2Af'+f}{8}(D')^2
    +\frac{6Af'+f}{8}(w')^2+\frac{f'ww'}4 .
\end{equation}
Only the coefficients of this linear operator are evaluated on the
given pair. Seek a positive decreasing comparison which vanishes more
slowly than linearly at the cylinder and grows linearly at large
outer radii. Take
\begin{equation}\label{explicitf}
 \symdef{comparison}{f}(r)=\left(\frac{|2(n-1)-r^2|^3}{3r^2+n-1}\right)^{1/4}.
\end{equation}
With $\symdef{scaled}{t}=r^2/(n-1)$, direct differentiation gives
\[
 \frac{2Af'+f}{f}=-\frac7{6t+2},\qquad
 \frac{6Af'+f}{f}=-\frac{12t+25}{6t+2}.
\]
Thus the squared $D'$ term is nonpositive. Since $6Af'+f<0$,
completing the square in $w'$ gives
\[
 \frac{6Af'+f}{8}(w')^2+\frac{f'ww'}4
 \le -\frac{(f')^2w^2}{8(6Af'+f)}.
\]
By Lemma~\ref{width}, $\mathcal P f<0$ on $R<r<\tau$ will follow from
\begin{equation}\label{threshold}
 \frac{8(6Af'+f)(f''+Af'+f/2)}{(f')^2}>\frac{37}{4}.
\end{equation}

The left side of~\eqref{threshold} minus $37/4$ equals
\begin{align*}
 &\frac{4116-12642(t-2)+15050(t-2)^2+4944(t-2)^3+72(t-2)^4}
 {4t(6t+2)(6t+9)^2}\\
 &\hspace{25mm}+\frac{28(n-2)(12t+25)(t-2)^2}{t(6t+9)^2}.
\end{align*}
For $t\ge2$ the first three terms of the numerator form a positive
quadratic in $t-2$. For $0<t<2$ combine the quadratic and cubic terms
using $15050+4944(t-2)>0$. This proves~\eqref{threshold}.

\subsection{A positive lower bound at the cylinder}
For a sufficiently small fixed $\symdef{shift}{\varepsilon}>0$ set
$\symdef{shifted}{f_\varepsilon}(r)=f(r-\varepsilon)$. Then $f_\varepsilon>0$ up to
$\tau$ and $\mathcal P f_\varepsilon<0$ on $(R,\tau]$. To verify
the latter assertion, consider
\[
 (r-R)(\tau+\varepsilon-r)^2
 \frac{\mathcal P f_\varepsilon(r)}{f_\varepsilon(r)} .
\]
It extends continuously to $[R,\tau]$ for $\varepsilon\ge0$ near zero.
At $R$ this follows from~\eqref{expand} and
$(r-R)(w')^2\to2/A(R)$. The limiting sign for $\varepsilon=0$
is negative by $6Af'+f<0$ there. Near $(\tau,0)$, $f_\varepsilon$ is
$(\tau+\varepsilon-r)^{3/4}$ times a smooth positive function.
Only the second derivative contributes to the limit, which is
$-3(\tau-R)/16$.
Strict negativity at $\varepsilon=0$ on the whole compact interval
proves the assertion. For $R>0$ take $\varepsilon<R$.

Let $\symdef{M}{M}$ be the integrating factor for the quotient $D/f_\varepsilon$, given by
\[
 M(r)=f_\varepsilon(r)^2
 \exp\int_\tau^r\left[
 A\left(1+\frac{(D')^2+3(w')^2}{4}\right)+\frac{ww'}4\right]ds .
\]
The product rule yields
\[
 \left[M\left(\frac D{f_\varepsilon}\right)'\right]'
 =-M\frac{\mathcal P f_\varepsilon}{f_\varepsilon}
        \frac D{f_\varepsilon}.
\]
By \eqref{expand} the integrand in the exponential is
$3/(2(r-R))+O(1)$, since $(w')^2=2/[A(R)(r-R)]+O(1)$ and
$D'$ and $ww'$ are bounded. Hence
\[
  M(r)\asymp (r-R)^{3/2}\qquad (r\downarrow R).
\]
In other words, there exist constants $0<\symdef{Mbound}{K_1}\le\bm{K_2}$
independent of $r$ such that
\[
 K_1(r-R)^{3/2}\le M(r)\le K_2(r-R)^{3/2}
 \qquad\text{for $r>R$ sufficiently close to $R$}.
\]
In fact, subtracting $3/(2(r-R))$ from the integrand leaves a
bounded function. Since $f_\varepsilon(R)>0$, the quotient
$M(r)/(r-R)^{3/2}$ has a finite positive limit. As $(D/f_\varepsilon)'$
is bounded, $M(D/f_\varepsilon)'\to0$ at $R$. Integrating twice gives

\begin{equation}\label{scalar}
 \frac{D(r)}{f_\varepsilon(r)}
 =\frac{2c}{f_\varepsilon(R)}+
 \int_R^r\left[-\frac{M\mathcal P f_\varepsilon}{f_\varepsilon}\right](s)
 \left(\int_s^r\frac{dt}{M(t)}\right)
 \frac{D(s)}{f_\varepsilon(s)}\,ds .
\end{equation}
The two kernel factors are positive for $R<s<r$ and have orders
$O(\sqrt{s-R})$ and $O((s-R)^{-1/2})$, respectively.
For this scalar iteration define a new sequence starting with $\symdef{scalariter}{D_{-1}}=0$. In~\eqref{scalar} use $\bm{D_j}$ on the left and $D_{j-1}$
on the right for $j\ge0$. By the argument in
Section~\ref{iterationsection}, the bounded kernel gives uniform
convergence of $D_j/f_\varepsilon$ to the unique continuous
solution $D/f_\varepsilon$ on $[R,\tau]$.

\begin{proof}[Fifth proof of Theorem~\ref{symmetry}]
 For $c>0$,
\begin{equation}\label{lower}
 D\ge D_j\ge D_0=2c\,\frac{f_\varepsilon}{f_\varepsilon(R)}>0 .
\end{equation}
In fact \emph{each} $D_j$ decreases strictly in $r$. Differentiating
the iteration gives
\[
 \mathcal P D_j=\frac{\mathcal P f_\varepsilon}{f_\varepsilon}
                  (D_j-D_{j-1})\le0 .
\]
Thus $(M D_j'/f_\varepsilon^2)'<0$ by~\eqref{direct} and the initial
flux vanishes since $M=O((r-R)^{3/2})$ and $D_j'$ is bounded by the
once-integrated formula. The same proof gives $D'<0$. Moreover,
$D-D_0=O(r-R)$, so the bounded kernel gives
$D-D_j=O((r-R)^{j+1})$. Hence
\begin{equation}\label{firstslope}
 D_j(R)=2c,\qquad D_j'(R+)=-c/(3A(R))\qquad (j\ge1).
\end{equation}
Subtracting the once-integrated formulas gives
$D'-D_j'=O((r-R)^j)$ near $R$ for $j\ge1$ and uniform convergence
of the derivatives, since
$M(r)^{-1}\int_R^r M(s)|\mathcal P f_\varepsilon(s)/f_\varepsilon(s)|\,ds$
is bounded. For $c<0$ both signs reverse, and for $c=0$ we have
$D=0$. At $|r|=r_0$ the two values of $D$ coincide and the two
values of $D'$ are opposite. Hence both initial displacements vanish.
As in the first proof, this gives $u_i'(x)=0$ exactly at $x=0$.
\end{proof}

\section*{Uniqueness of the profile curve}

It remains to study the two curves of horizontal points introduced
in \cite{PengC}. We use the notation of \cite{PengU}. For
$0<R<r_0$ or $R<-\sqrt{2n}$ we use the initial radius $R$ as a subscript
to distinguish the shooting solutions. Consider the initial value problem
\[
 \frac{\symdef{shoot}{u_R}''}{1+(u_R')^2}=A(u_R)+\frac{x}{2}u_R',
 \qquad u_R(0)=R,\qquad u_R'(0)=0.
\]
Let $x=\bm{g_R}(r)$ be the inverse function for small $x>0$. Then
\begin{equation*}\tag{2}\label{g}
 \bm{\varphi_R}'=\frac{g_R''}{1+(g_R')^2}=-A(r)g_R'-\frac{g_R}{2},
 \qquad g_R(R)=0,\qquad g_R'(R+)=+\infty .
\end{equation*}
Here $\varphi_R=\arctan g_R'$. In the second family the physical
initial radius is $-R$. We denote the first horizontal point of
$g_R$ in signed coordinates by $(\symdef{endpoint}{x_R},\bm{\bar R})$, where $x_R=g_R(\bar R)$ and
$g_R'(\bar R)=0$. Thus the two curves of horizontal points in
the first quadrant are
\[
 \symdef{loci}{L_1}=\{(x_R,-\bar R):R<-\sqrt{2n}\},\qquad
 \bm{L_2}=\{(x_R,\bar R):0<R<r_0\}.
\]
As in \cite{PengU}, we call a branch short if $x_R<\sqrt2$.

We recall the role of $\symdef{eta}{\eta_R}$ in the comparison theorem of
\cite[Lemma~10]{PengC}. In our notation,
\begin{equation*}\tag{3}\label{eta}
 \frac{\eta_R}{1+(g_R')^2}
 =\frac12+\frac{n-1}{r^2}
    +2\big(A(R)-A(r)\big)g_R'\varphi_R'.
\end{equation*}
In \cite{PengU}, the positivity of $\eta_R$ on short branches
was used to prove the monotonicity of $L_1$ and $L_2$.
The iterations in Sections~\ref{iterationsection}, \ref{pairedsection} and~\ref{directsection} compare two branches of
the same profile with initial value $c$. Here we compare solutions
with initial value zero and different initial radii. To do this we
iterate the linearized angle, starting with
\[
 g_R'(r)\big(A(R)+r-R\big).
\]
Although this function vanishes at $\bar R$, the first correction is
strictly positive there. We prove in Theorem~\ref{variation} below
that on each family the short parameters form an interval and
\[
 \frac{d\bar R}{dR}>0,\qquad \frac{dx_R}{dR}>0
\]
on this interval. This is the step that dispenses with the verification
of $\eta_R>0$.

Yile Liu obtained the bound $x<\sqrt2$ for the common endpoint of
the two shooting arcs by a weighted Wronskian argument
\cite[Proposition~4.3, (4.14)--(4.17)]{Liu}.
See also Perdomo and Wei~\cite[Proposition~3.2]{PW} and
Figueiredo~\cite[Proposition~3.1(3)]{Fig}. For $n=2$,
Duan~\cite[Lemma~6]{Duan} proved the more general inequality
$(-x_-)x_+<2$, which gives $x_+<\sqrt2$ by reflection symmetry.
For $L_1$ and $L_2$, the following lemma and its proof are taken
from~\cite[Propositions~2.2--2.3 and Corollary~2.4]{PengU}.

\begin{intersectionlemma}[The intersection bound]
\[
  0<x<\sqrt2\qquad\text{for every }(x,r)\in L_1\cap L_2 .
\]
\end{intersectionlemma}
\begin{proof}
If $(x,r)$ corresponds to initial radii $a$ and $b$,
we apply \eqref{radialbounds} in Lemma~\ref{shortbounds} first
to $(a,r)$ and then to $(-b,-r)$, obtaining
\[
 (r_0^2-a^2)x^2<2(r^2-a^2),\qquad
 (b^2-r_0^2)x^2<2(b^2-r^2).
\]
Adding these inequalities gives $x^2<2$.
\end{proof}

\begin{proof}[Proof of the Main Theorem]
By Proposition~\ref{convex} and Theorem~\ref{symmetry}, the profile
is strictly convex and symmetric with respect to the $r$-axis.
In particular $a=u_1(0)<r_0$ and $b=u_2(0)>\sqrt{2n}$, the latter
inequality following from $b^2=F_2(0)>2n$. Since neither graph
has a horizontal point in $0<x<x_+$, the two inverse functions
starting at $a$ and $-b$ reach their first horizontal points at the
same physical point. This gives an intersection of $L_1$ and $L_2$.

By the preceding lemma, every intersection lies in $0<x<\sqrt2$.
By Theorem~\ref{variation}, in this strip the physical radius is
a strictly decreasing function of $x$ on $L_1$ and a strictly
increasing function of $x$ on $L_2$. Hence there is at most one
intersection. The point and the tangent line there determine the
profile by \eqref{arc}. The existence follows from
\cite[Theorem following (5)]{Angenent}.

Finally, the orbit space of a connected compact embedded hypersurface
of revolution is a circle or a closed interval. In the latter case the
two end orbits are points on the axis and the hypersurface is a
topological sphere. Thus for the topology in the Main Theorem the
profile is simple and closed in $r>0$. See also \cite[Section~2]{PW}.
The rotation axis passes through the origin. Indeed, if a rotation preserving
the hypersurface takes the origin to a point $\symdef{center}{\vec q}$, the self-shrinker
equations with centers $0$ and $\vec q$ imply that $\vec q$ is tangent
everywhere. At a maximum of $\langle\vec X,\vec q\rangle$ this gives
$\vec q=0$. Thus an orthogonal transformation suffices to identify the
axes. This completes the proof.
\end{proof}

\appendix
\section{Comparison of the slopes for different initial radii}\label{shooting}

Following~\cite[Section~3.2]{PengC}, we denote the linearized angle by
\begin{equation}\label{h}
 \symdef{hR}{h_R}(r)=\lim_{\symdef{increment}{\varepsilon}\to0}
 \frac{\varphi_{R+\varepsilon}(r)-\varphi_R(r)}{\varepsilon},
 \qquad R<r\le\bar R .
\end{equation}
The radius $r$ is fixed in this limit. At $r=\bar R$ we use the regular
continuation of~\eqref{g} past the first horizontal point. For initial
radii $\symdef{tworadii}{R_1},\bm{R_2}$ write $\bm{\bar R_1},\bm{\bar R_2}$
for the corresponding terminal radii in the signed coordinate.

\begin{theorem}\label{variation}
On every short branch, $h_R>0$ on $(R,\bar R]$ and
\begin{equation}\label{gain}
 \frac{h_R(r)}{g_R'(r)}> A(R)+r-R,\qquad
 \left(\frac{h_R}{g_R'}\right)'(r)>1
 \qquad(R<r<\bar R).
\end{equation}
In each family the set of short parameters is an interval. On this
interval both $x_R$ and $\bar R$ have strictly positive derivatives
with respect to $R$.
If $R_1<R_2$ are short parameters of the same family, then
$\bar R_1<\bar R_2$ and, for $R_2<r<\bar R_1$,
\begin{equation}\label{finite}
 \frac{g_{R_2}'(r)}{g_{R_1}'(r)}
 >
 \frac{\sin\varphi_{R_2}(r)}{\sin\varphi_{R_1}(r)}
 >
 \frac{\rho(R_2)}{\rho(R_1)}
 \exp\!\left(\frac{(r-R_1)^2-(r-R_2)^2}{2}\right)>1 .
\end{equation}
If $R_2<\bar R_1$, the strict slope ordering persists at $\bar R_1$.
\end{theorem}
For earlier monotonicity results, see
\cite[Theorem~5.1]{PengU} and \cite[Propositions~6.1 and~8.1]{PW}.
We give the details for the singular initial data in \eqref{g}.
Up to the end of the proof of Theorem~\ref{variation} we use
only the differential equations and the estimates proved below.
The comparison involving $\eta_R$ is discussed separately afterwards.

\subsection{Existence of the first horizontal point}
Consider the maximal interval starting at $R$ on which
$g_R'>0$ and $r$ has the sign of $R$.
Fix $R$ and omit its subscript when this causes no confusion.
We apply \eqref{uF} and \eqref{F} as in \cite[Lemma~2.1]{PengU}
and \cite[(3)--(4)]{Duan}. On the corresponding interval for $u$,
we have
\begin{equation}\label{facts}
 \begin{aligned}
 F<R^2<2(n-1),\quad F'<0 &\qquad\text{in the inner family},\\
 F>R^2>2n,\quad F'>0 &\qquad\text{in the reflected outer family}.
 \end{aligned}
\end{equation}
Indeed $F'(0)=F''(0)=F'''(0)=0$ and
$F^{(4)}(0)=2A(R)^2(R^2-2n)$. Up to a first positive zero of
$F'$, the first equation in \eqref{uF} gives $u''>0$ in both
families. At such a zero \eqref{F} would give $F''<0$ in the
inner family and $F''>0$ in the outer family, a contradiction.
Hence $u''>0$ and $\varphi'<0$ throughout the interval.

Since $F(g(r))=r^2-rg/g'$, equation~\eqref{g} gives
\begin{equation}\label{log}
 (\log\sin\varphi)'=-A-\frac{g}{2g'}
          =-\frac{2(n-1)-F(g(r))}{2r}.
\end{equation}
Using~\eqref{facts} and $\sin\varphi_R(R+)=1$, we obtain
\begin{equation}\label{power}
 \sin\varphi_R(r)<\left(\frac Rr\right)^{[2(n-1)-R^2]/2}.
\end{equation}
For $R>0$ this is~\cite[Proposition~3.1]{PengU}.

Since $g'$ is decreasing, the equation can be continued at every
finite nonzero endpoint until $g'$ vanishes. If $R>0$ and $g'>0$
up to infinity, then $g'\to0$ by \eqref{power}. For fixed $s>R$,
concavity gives $g(r)-rg'(r)\ge g(s)-s g'(r)>g(s)/2$ for all large
$r$. By \eqref{g}, $\varphi'<-g(s)/4$, which is impossible.
If $R<0$ and $g'>0$ up to $0$, then $g'=\symdef{littleo}{o}(|r|)$ by \eqref{power}
since $R^2>2n$. The finite limit $g(0)$ is positive and
$\varphi'\to-g(0)/2$. Integration contradicts $g'=o(|r|)$.
Thus $\bar R$ exists and has the sign of $R$.

The inverse functions depend smoothly on $R$ at every fixed interior
point by \eqref{expand} and ordinary smooth dependence.
Since $g_R''(\bar R)=-x_R/2<0$, the implicit function theorem
gives smooth dependence of $x_R$ and $\bar R$ and justifies the
continuation used in~\eqref{h}.

\subsection{Estimates of the initial radii}
We give the estimates from \cite[Propositions~2.2, 2.3 and~3.2]{PengU}
that enter the comparison. The first estimate holds on the whole
initial arc, irrespective of its length.

\begin{lemma}\label{shortbounds}
Let $\symdef{kr}{k_R}=|r_0^2-R^2|$. For either family and $R<r\le\bar R$, we have
\begin{equation}\label{radialbounds}
 g(r)^2<\frac{2|r^2-R^2|}{|r_0^2-R^2|},\qquad
 g(r)g'(r)<\frac{2|r|}{|r_0^2-R^2|}.
\end{equation}
If $0<R<r_0$ and $x_R<\sqrt2$, then
\begin{equation}\label{innerbound}
 k_R=r_0^2-R^2>\sqrt{4n-3}-1>1 .
\end{equation}
\end{lemma}
\begin{proof}
By \eqref{facts} and $F(g(r))=r^2-rg/g'$,
\[
 \frac{g'}{g}<\frac{r}{r^2-R^2}
       =\left(\log\sqrt{|r^2-R^2|}\right)' \qquad(R<r<\bar R).
\]
Thus $g/\sqrt{|r^2-R^2|}$ decreases strictly from
$\sqrt{2/|r_0^2-R^2|}$ by \eqref{expand}. This gives the first
bound, also at $\bar R$. Multiplying the last differential inequality
by $g^2$ gives the second one in the interior, and $g'(\bar R)=0$.

For the inner family this implies $u^2>R^2+k_Rx^2/2$.
Suppose $x_R<\sqrt2$ and $k_R/(2R)\le1/\sqrt2$. Let
$\theta=\arctan u'$ and $\symdef{thetastar}{\theta_*}(x)=\arcsin(x/\sqrt2)$.
Since $A$ is strictly decreasing, for $0<x<x_R$ we have
\begin{align*}
 \theta'-\frac x2\tan\theta
 &=A(u)<\frac{k_R(1-x^2/2)}{2\sqrt{R^2+k_Rx^2/2}}\\
 &\le\frac{1}{\sqrt2}\sqrt{1-x^2/2}
      =\theta_*'-\frac x2\tan\theta_* .
\end{align*}
Both angles vanish at zero. The integrating factor argument in
Lemma~\ref{count}, on each compact subinterval starting at zero,
gives $\theta<\theta_*$. This contradicts
$\theta(x_R-)=\pi/2>\theta_*(x_R)$. Hence $k_R^2>2R^2$,
which gives \eqref{innerbound}.
\end{proof}

\subsection{Estimates of the derivatives on a short branch}
For a single shooting solution we write the weight in~\eqref{weight}
without the branch index. As in Liu~\cite[(4.41)]{Liu}, we have
\begin{equation}\label{W}
 \symdef{weight}{W}=\rho e^{-g^2/4}\cos\varphi,\qquad
 \frac{W'}{W}=\frac{A}{\cos^2\varphi}.
\end{equation}
The second identity follows from~\eqref{g}. In particular $W'/W$ is
the coefficient of the first derivative in the linearized angle
equation of~\cite[Section~3.2]{PengC}. Thus $W$ is an integrating
factor for that equation.

\begin{lemma}\label{products}
On a short branch, for $R<r<\bar R$,
\begin{equation}\label{prod}
 (gg')'<0,\qquad gg'<\frac{1}{A(R)},\qquad
 \frac{g}{2g'}>r-R,\qquad 0<-g\varphi'<1.
\end{equation}
\end{lemma}

For $n=2$ see Duan~\cite[Lemmas~9 and~11, (11), (13)]{Duan}
for the first inequality. For the inner family, see also
\cite[Lemma~5.2, (5.3) and its proof]{PW} for the first three
inequalities. The last is~\cite[Lemma~5.1, (5.1)]{PW} in inverse
coordinates. On a closed profile, compare
\cite[Proposition~4.3, (4.14)]{Liu} and
\cite[Proposition~3.1(2)]{Fig}. We include a common proof for the
two signed families.

\begin{proof}
Differentiating $2uu''=(1+(u')^2)(2(n-1)-F)$ gives
\[
 \frac{2u^2u'''}{1+(u')^2}
 =-uF'+u'\bigl(2(n-1)-F\bigr)\bigl(2(n-1)-F-1\bigr).
\]
In the inner family, \eqref{facts} and \eqref{innerbound} give
$2(n-1)-F>k_R>1$. In the outer family
$2(n-1)-F<-2$. Thus~\eqref{facts} gives $u'''>0$ in both cases.
As $(xu''-u')'=xu'''>0$, inversion gives
\[
 (gg')'=\frac{u'-xu''}{(u')^3}<0,\qquad
 \lim_{r\downarrow R}gg'=\lim_{x\downarrow0}\frac{x}{u'}=\frac1{A(R)}.
\]
Integrating $gg'$ gives $g^2/2>(r-R)gg'$.

Where $A\le0$, $-g\varphi'=Agg'+g^2/2\le g^2/2<1$.
On the initial interval where $A>0$, use $1+A'=-A/r$ to obtain
\begin{equation}\label{barrier}
 \bigl[W(1+g\varphi')\bigr]'=WA\left(1+\frac{gg'}{r}\right).
\end{equation}
The last factor is positive for $r>0$. For $R<0$,
\eqref{radialbounds} gives $gg'<-2r/k_R<-r$, since
$k_R=R^2-2(n-1)>2$.
Hence the right side is again positive. The bracket tends to zero
at $R$, so integration proves the last assertion.
\end{proof}

\subsection{From one branch to a variation}
By~\eqref{log} and~\eqref{prod}, on a short branch
\begin{equation}\label{firstbound}
 \sin\varphi_R(r)<\frac{\rho(R)}{\rho(r)}
                      \exp\!\left(-\frac{(r-R)^2}{2}\right).
\end{equation}
For $R>0$ the square of the right side is
\[
 \left(\frac Rr\right)^{2(n-1)}
       \exp\!\left(\frac{R^2-(r-2R)^2}{2}\right).
\]
Liu obtains this bound for the squared axial component of the unit
tangent in the proof of Lemma~7.3 for $n=2$ and $0<R<1$
\cite[page~23]{Liu}, and on the matched lower arc for $n\ge3$
\cite[(10.25)--(10.26)]{Liu}. For the upper arc with $n\ge3$,
\cite[(10.33), (10.36)--(10.37)]{Liu} gives the corresponding bound
at the cylinder. In dimension two the inner
estimate is also~\cite[Proposition~3.4, (3.6)]{PengU}, since
$1+1/(g')^2=1/\sin^2\varphi$.

The logarithm of the right side of~\eqref{firstbound} changes at rate
$A(R)+r-R$ as the initial radius varies. For $R<r<\bar R$,
formula~\eqref{h} gives
\begin{equation}\label{quotient}
 \lim_{\varepsilon\to0}\frac1\varepsilon
 \log\frac{\sin\varphi_{R+\varepsilon}(r)}{\sin\varphi_R(r)}
      =\frac{h_R(r)}{g_R'(r)} .
\end{equation}
For fixed $R$, write $\symdef{h}{h}=h_R$ as in \cite{PengC}. This suggests
starting the iteration with
\begin{equation}\label{start}
 \symdef{hstart}{h_{R,0}}(r)=g'(r)\bigl(A(R)+r-R\bigr).
\end{equation}

\subsection{Iteration of the linearized angle}

For functions of $r$ define
\[
 \symdef{linear}{\mathcal L} h=\left(\frac{(Wh)'}{W}\right)'
                  +\frac{h}{2\cos^2\varphi} .
\]
Then $\mathcal L h=0$ is the linearized equation
in~\cite[Section~3.2, (3.9)]{PengC}. Indeed, by~\eqref{g}, \eqref{h} and~\eqref{W},
\begin{equation}\label{increments}
 \begin{aligned}
 g_{R+\varepsilon}'-g_R'&=\varepsilon\,\frac{h}{\cos^2\varphi}
                            +o(\varepsilon),\\
 g_{R+\varepsilon}-g_R&=-2\varepsilon\,\frac{(Wh)'}{W}
                            +o(\varepsilon).
 \end{aligned}
\end{equation}
Smooth dependence at each fixed $r>R$ permits differentiation of the
second expansion in $r$. Comparing it with the first gives the equation.

\begin{proposition}\label{iterate}
On a short branch let $h_{R,0}$ be given by~\eqref{start}. For fixed $R$
the second subscript $j$ counts the successive approximations. For $j\ge0$ define
\begin{align}
 \symdef{hiter}{h_{R,j+1}}(r)&=h_{R,0}(r)+\int_R^r \symdef{kernel}{K_R}(r,s)\bm{h_{R,j}}(s)\,ds,
 \label{iteration}\\
 K_R(r,s)&=-W(s)(\mathcal Lh_{R,0})(s)\,h_{R,0}(r)
             \int_s^r\frac{dt}{W(t)h_{R,0}(t)^2} .
 \label{kernel}
\end{align}
The kernel is bounded and strictly positive for $R<s<r\le\bar R$,
with its terminal value defined by a limit. The functions $Wh_{R,j}$
converge uniformly to $Wh$ on $[R,\bar R]$. Moreover,
\begin{equation}\label{pos}
 h(r)\ge h_{R,1}(r)>h_{R,0}(r)\ge0
       \quad(R<r\le\bar R),\qquad
 (h/h_{R,0})'>0\quad(R<r<\bar R).
\end{equation}
\end{proposition}

\begin{proof}
\emph{The sign of the kernel.}
Since $(Wg')'=-Wg/(2\cos^2\varphi)$, substitution of~\eqref{start} gives
\begin{equation}\label{residual}
 -\cos^2\varphi\,\mathcal Lh_{R,0}=\frac g2+\varphi'(gh_{R,0}-1).
\end{equation}
By~\eqref{prod}, $gh_{R,0}=A(R)gg'+(r-R)gg'<1+g^2/2$.
As $\varphi'<0$, the right side of~\eqref{residual} is greater than
$g(1+g\varphi')/2>0$. This proves positivity in the interior.

\smallskip
\noindent\emph{The initial endpoint.}
The solution $u_R$ is even and analytic at zero,
with $u_R(x)=R+A(R)x^2/2+O(x^4)$. Inverting first in $x^2$ gives
\begin{equation}\label{initial}
 g=\sqrt{\frac{2(r-R)}{A(R)}}(1+O(r-R)),\quad
 g'=\frac{1+O(r-R)}{\sqrt{2A(R)(r-R)}},\quad
 \frac{g}{2g'}=r-R+O((r-R)^2).
\end{equation}
After the square roots are extracted the expansions are analytic
in $r-R$ and $R$. Integrating~\eqref{log} therefore gives
\[
 \log\sin\varphi_R(r)=\log\frac{\rho(R)}{\rho(r)}-\frac{(r-R)^2}{2}+O((r-R)^3).
\]
Using~\eqref{quotient} at fixed $r$ yields
\begin{equation}\label{initialh}
 \frac{h}{g'}=A(R)+(r-R)+O((r-R)^2),\qquad
 \frac h{h_{R,0}}=1+O((r-R)^2).
\end{equation}
In particular $Wh_{R,0}^2=O((r-R)^{-1/2})$ and
$Wh_{R,0}^2(h/h_{R,0})'\to0$. Also $gh_{R,0}=1+O(r-R)$, so
$W\mathcal Lh_{R,0}=O(1)$ by~\eqref{residual}.

\smallskip
\noindent\emph{The integral equation.}
The identity
\begin{equation}\label{wronskian}
 \bigl[Wh_{R,0}^2(h/h_{R,0})'\bigr]'=-Wh\mathcal L h_{R,0}
\end{equation}
follows from $\mathcal L h=0$. Integrate twice from $R$,
using~\eqref{initialh}, to obtain
\begin{equation}\label{volterra}
 h(r)=h_{R,0}(r)+\int_R^r K_R(r,s)h(s)\,ds .
\end{equation}
The integrals converge at $R$ since $h=O((r-R)^{-1/2})$ and
$1/(Wh_{R,0}^2)=O(\sqrt{r-R})$. In particular
$h_{R,0}(r)\int_R^r dt/(Wh_{R,0}^2)=O(r-R)$ there.
Compare the integral representation in the second proof
of~\cite[Section~3.1, Lemma~9]{PengC}.
Here the comparison function is singular at one end and zero at
the other, so we also check the kernel at the latter endpoint.

\smallskip
\noindent\emph{The terminal endpoint.}
At $\bar R$, $W>0$ and $h_{R,0}$ has a simple zero, since
$h_{R,0}'(\bar R)=-x_R(A(R)+\bar R-R)/2<0$.
For every fixed $R\le s<\bar R$, taking the ratio of the integral
and $1/h_{R,0}(r)$ gives
\begin{equation}\label{kernelend}
 \lim_{r\uparrow\bar R}
 h_{R,0}(r)\int_s^r\frac{dt}{W(t)h_{R,0}(t)^2}
 =\frac{1}{-W(\bar R)h_{R,0}'(\bar R)}>0.
\end{equation}
The expression with $s=R$ dominates the one for every $s\ge R$.
It is bounded at both endpoints, as is $W\mathcal L h_{R,0}$.
Thus for some constant $\symdef{bound}{C}>0$ we have $0<K_R(r,s)\le C$ for $R<s<r\le\bar R$. Dominated convergence
extends~\eqref{volterra} to $\bar R$.

\smallskip
\noindent\emph{Convergence and strict comparison.}
By~\eqref{initialh}, $h-h_{R,0}=O((r-R)^{3/2})$, so its supremum norm is
finite. Subtracting~\eqref{iteration} from~\eqref{volterra} repeatedly gives
\begin{equation}\label{error}
 |h(r)-h_{R,j}(r)|\le \|h-h_{R,0}\|_\infty
                       \frac{C^j(r-R)^j}{j!}.
\end{equation}
Every difference on the left extends by zero at $R$. The functions
$Wh_{R,j}$ have the common initial limit $\rho(R)A(R)$ and converge
uniformly on the closed interval. Since the kernel is positive and
$h_{R,0}>0$ in the interior, $h_{R,1}>h_{R,0}$ on $(R,\bar R]$, including the
point where $h_{R,0}=0$. The iterates are increasing, so $h\ge h_{R,1}$.
Finally, integration of~\eqref{wronskian} gives $(h/h_{R,0})'>0$.
\end{proof}

Since $h/g'=(h/h_{R,0})(A(R)+r-R)$, Proposition~\ref{iterate} proves
both inequalities in~\eqref{gain}. In particular
$(h/g')'=(h/h_{R,0})'(A(R)+r-R)+h/h_{R,0}>1$.

\begin{remark}\label{powergain}
The power bound~\eqref{power} also gives a quantitative comparison.
In~\eqref{gain} one may replace $A(R)+r-R$ and $1$ by
$A(R)+R\log(r/R)$ and $R/r$, respectively. For $R>0$ this follows
at once from $\log(r/R)<r/R-1$.

For $R<0$, repeat the iteration with
$\symdef{hpower}{\widetilde h_{R,0}}(r)=g'(r)\bigl(A(R)+R\log t\bigr)$, where $\symdef{ratio}{t}=r/R\in(0,1)$.
The estimates at $R$ are unchanged since $R\log(r/R)=r-R+O((r-R)^2)$.
The new residual is
\[
 -t\cos^2\varphi\,\mathcal L \widetilde h_{R,0}=
 \frac g2+\varphi'(gt \widetilde h_{R,0}-1)-\frac{g'\cos^2\varphi}{|r|}.
\]
Now $A(R)gg'<t$ by~\eqref{radialbounds}, and
$r\log t<r-R<g/(2g')$. Thus $gt \widetilde h_{R,0}<t^2+g^2/2$.
Also, by~\eqref{log},
\[
 (\cos^2\varphi)'=\frac{\sin^2\varphi}{|r|}
       \bigl(F(g(r))-2(n-1)\bigr),\qquad
 F(g(r))-2(n-1)=\frac{2|r|(-\varphi')}{g'}.
\]
As $\sin^2\varphi<t^{k_R}<t^2$ and $F(g(r))$ increases, integration yields
\[
 \cos^2\varphi<\bigl(F(g(r))-2(n-1)\bigr)
             \int_R^r\frac{|s|}{R^2}\,ds
       =\frac{|r|(-\varphi')}{g'}(1-t^2).
\]
Consequently $-t\cos^2\varphi\,\mathcal L\widetilde h_{R,0}$ again exceeds
$g(1+g\varphi')/2$. This proves the assertion by the same iteration.
\end{remark}

\subsection{Monotonicity of the curves of horizontal points}
\begin{proof}[Completion of the proof of Theorem~\ref{variation}]
Differentiate $g_R'(\bar R)=0$ and $x_R=g_R(\bar R)$ using
\eqref{increments}. Since $g_R''(\bar R)=-x_R/2$, we obtain
\begin{equation}\label{endpoints}
 \frac{d\bar R}{dR}=\frac{2h(\bar R)}{x_R}>0,\qquad
 \frac{dx_R}{dR}=-2\,\frac{(Wh)'(\bar R)}{W(\bar R)} .
\end{equation}
For the moving endpoint formulas see also
\cite[(4.55)--(4.56)]{Liu} and~\cite[(4.4)]{PW}.
To determine the sign of $dx_R/dR$, observe that
\begin{equation}\label{identity}
 \bigl[g'Wh+2\varphi'(Wh)'\bigr]'
   =\left(1+\frac{2(n-1)}{r^2}\right)g'(Wh)' .
\end{equation}
Indeed, use $\varphi''=(n-1)g'/r^2-Ag''$ and
$(Wh)''=(A(Wh)'-Wh/2)/\cos^2\varphi$.
The expression in brackets tends to zero at $R$. Indeed, by
\eqref{initial} and $(Wg')'=-Wg/(2\cos^2\varphi)$,
\[
 Wg'=\rho(R)\left(1-\frac{r-R}{2A(R)}+O((r-R)^2)\right).
\]
Multiplying by the analytic expansion of $h/g'$ in \eqref{initialh}
and differentiating gives
\[
 Wh=\rho(R)A(R)+O(r-R),\qquad (Wh)'=\rho(R)/2+O(r-R).
\]
Thus $g'[Wh-2A(Wh)']-g(Wh)'=O(\sqrt{r-R})$.

If $(Wh)'(\bar R)\ge0$, the equation
$((Wh)'/W)'=-h/(2\cos^2\varphi)<0$ implies $(Wh)'>0$ throughout
the interior. By~\eqref{identity} the bracket must then be positive
at $\bar R$. Its value there is $-x_R(Wh)'(\bar R)\le0$, a contradiction.
This proves $dx_R/dR>0$.

In each family the set of short parameters is an interval.
Indeed, $x_R$ increases strictly on each connected component. If its
left endpoint were interior to the parameter range, continuity would
give $x_R=\sqrt2$ there, which is incompatible with increase into
the component. See also~\cite[Theorem~5.1]{PengU} and
\cite[Proposition~6.1 and Lemma~9.1]{PW}.

Let $R_1<R_2$ be short parameters of the same family. All intermediate
parameters are short and $\bar R_1<\bar R_2$. For $R_2<r<\bar R_1$,
integrating~\eqref{quotient} and using~\eqref{gain} gives
\[
 \log\frac{\sin\varphi_{R_2}(r)}{\sin\varphi_{R_1}(r)}
   =\int_{R_1}^{R_2}\frac{h_a(r)}{g_a'(r)}\,da
   >\int_{R_1}^{R_2}\bigl(A(a)+r-a\bigr)\,da .
\]
This gives the explicit bound in~\eqref{finite}. Since
$g'/\sin\varphi=\sqrt{1+(g')^2}$ increases with $g'>0$, the ordinary
slope ratio is still larger. Moreover,
\[
 \left(\log\frac{\sin\varphi_{R_2}}{\sin\varphi_{R_1}}\right)'(r)
 =\int_{R_1}^{R_2}
    \left(\frac{h_a}{g_a'}\right)'(r)\,da>R_2-R_1 .
\]
Thus the normalized slope ratio divided by the explicit lower
bound in~\eqref{finite} is strictly increasing in $r$. By
Remark~\ref{powergain}, both conclusions hold also for the ratio
of the power bounds in~\eqref{power}.

Finally, for $R_2<r\le\bar R_1$,
\begin{equation}\label{difference}
 g_{R_2}'(r)-g_{R_1}'(r)
   =\int_{R_1}^{R_2}\frac{h_a(r)}{\cos^2\varphi_a(r)}\,da>0 .
\end{equation}
Even at the terminal point of the first branch, the first correction
in~\eqref{iteration} gives a strictly positive lower bound for the
integrand.
\end{proof}

\subsection{Three comparison functions}
On $R<r<\bar R$, the initial approximation satisfies
\begin{equation}\label{three}
 A(R)g'\left(1+\frac{g^2}{2}\right)
   < h_{R,0}(r)=g'(r)\bigl(A(R)+r-R\bigr)
   < A(R)g'+\frac g2 .
\end{equation}
Integrate $gg'<1/A(R)$ for the first inequality and use~\eqref{prod}
for the second. The left member is Duan's comparison function for
$n=2$ in signed coordinates~\cite[Lemma~11, pp.~13--14]{Duan}.
Duan denotes our integrating factor by $m_1$ and his Wronskian
by $W$. His identity is the analogue
of~\eqref{wronskian}.

The right member $\symdef{hbar}{\bar h}=A(R)g'+g/2$ satisfies
$\bar h(\bar R)=x_R/2$. The calculation for $\bar h$ in the proof of
\cite[Section~3.2, Lemma~10]{PengC} gives
$-\mathcal L\bar h=g\eta_R/2$, so
\begin{equation}\label{oldidentity}
 \bigl[W\bar h^2(h/\bar h)'\bigr]'=\frac12 Wg\eta_Rh .
\end{equation}
Liu \cite[(4.38)--(4.46)]{Liu} uses this identity on matched arcs.
This choice of comparison function leads to the sign condition on
$\eta_R$ in \eqref{eta}. In Proposition~\ref{iterate} the sign of the
kernel follows from \eqref{residual} and \eqref{prod} directly.

For comparison, if one uses \cite[Corollary~4.6]{PengU}, then
$\eta_R>0$ on every short branch. By \eqref{initial} and
\eqref{initialh} the initial weighted Wronskian in
\eqref{oldidentity} vanishes and $h/\bar h\to1$. Integration gives
\begin{equation}\label{strong}
 \frac{h}{\bar h}>1,\qquad \left(\frac{h}{\bar h}\right)'>0
 \qquad (R<r<\bar R).
\end{equation}
For an arclength version of this comparison, see
\cite[(4.5)--(4.7) and Lemma~4.3]{PW}.
To see that this stronger result also implies \eqref{gain}, observe that
\[
 \frac h{g'}=\frac h{\bar h}\left(A(R)+\frac{g}{2g'}\right),
 \qquad
 \left(\frac{g}{2g'}\right)'=1-\frac{(gg')'}{2(g')^2}>1.
\]
For two short parameters $R_1<R_2$ in the same family and
$R_2<r<\bar R_1$, integration of~\eqref{quotient} now yields
\[
 \log\frac{\sin\varphi_{R_2}(r)}{\sin\varphi_{R_1}(r)}
 >
 \log\frac{\rho(R_2)}{\rho(R_1)}
    +\frac12\int_{R_1}^{R_2}\frac{g_a(r)}{g_a'(r)}\,da .
\]
Using $g_a(r)/(2g_a'(r))>r-a$ gives~\eqref{finite}.
The proof using \eqref{residual} is independent of \eqref{strong}.

\section{Successive upper and lower bounds for a single graph}\label{original}

\noindent\textit{Research note by Codex and Peng Peng.}

For $R,\tau$ as in Proposition~\ref{oneside} let $g_1,g_2$ again be the
two inverse branches starting at $(c,R)$. Take $g=g_1$ or $g=-g_2$. Thus $g(R)=c$ or $-c$,
respectively, and $\varphi=\arctan g'$ is $\varphi_1$ or $-\varphi_2$.
In both cases $\varphi(R+)=\pi/2$. Peng's integral equations
\cite[Remark~4.4]{PengU} take the form
\begin{equation}\label{old}
 g(r)=g(R)+\int_R^r\tan\varphi\,ds,\qquad
 \rho(r)\sin\varphi(r)=\rho(R)-\frac12\int_R^r\rho g\cos\varphi\,ds .
\end{equation}
The original two-dimensional argument starts on the axis and bounds
a single positive-slope branch. We distinguish interval bounds from
substitution of a single approximation. Both versions below are
extensions to displaced initial points.

\begin{proposition}\label{interval}
For each fixed $R,c$ in Proposition~\ref{oneside}, the upper and
lower bounds obtained by the initialization and successive
intersections described below converge to the solution of \eqref{old}.
The convergence is uniform for $g$ on $[R,\tau]$ and for
$\sqrt{r-R}\,g'$ on $(R,\tau]$.
\end{proposition}

\begin{proof}
From~\eqref{expand}, $\sin\varphi=1-A(R)(r-R)+O((r-R)^{3/2})$.
Near $R$ one may start between
$1-3A(R)(r-R)/2$ and $1-A(R)(r-R)/2$.
Fix $\symdef{cb}{C}\ge |c|$. Choose $0<\bm{\delta}<\tau-R$ so small that
$3A(R)\delta<1$ and
\[
 \left(\frac{C}{2}+\sqrt{\frac{2\delta}{A(R)}}\right)
 \sqrt{3A(R)\delta}<
 \min\left\{\frac{A(R)}2,\,
 A(R+\delta)(1-3A(R)\delta/2)-\frac{A(R)}2\right\}.
\]
This is possible since the minimum tends to $A(R)/2>0$.
Inside the bounds we have
$\sqrt{A(R)(r-R)/2}\le\cos\varphi\le\sqrt{3A(R)(r-R)}$ and
$|g|\le |c|+2\sqrt{2\delta/A(R)}$. Now
$-(\sin\varphi)'=A\sin\varphi+g\cos\varphi/2$ lies strictly between
$A(R)/2$ and $3A(R)/2$, excluding a first exit.
For $R+\delta<r\le\tau$ the decrease of
$g^2/4-\log\cos\varphi$ gives
\[
 \cos\varphi(r)\ge
 \sqrt{\frac{A(R)\delta}{2}}\,
 \exp\left[-\frac14\left(C+2\sqrt{\frac{2\delta}{A(R)}}\right)^2\right].
\]
Denoting this constant by $\symdef{m}{m}$, start with
$-\sqrt{1-m^2}\le\sin\varphi\le\sqrt{1-m^2}$ on this remaining
interval. The same initialization works for all $|c|\le C$.

At each step integrate the bounds for $\tan\varphi$ to bound $g$,
using the increase of $s/\sqrt{1-s^2}$ for $-1<s<1$.
Take the range of $g\cos\varphi$ over the current intervals for
$g$ and $\sin\varphi$, including the possible maximum of cosine at
zero. Insert that range into the second equation of~\eqref{old}
and intersect with the old interval. The true functions stay enclosed.

Write $\symdef{err}{e_j}(t)$ for the supremum, over $0<s\le t$, of the width of
the $j$th interval for $\sin\varphi(R+s)$ divided by $s$.
The initial bounds give $e_0(\tau-R)<\infty$ and
$\cos\varphi(R+s)\asymp\sqrt s$ throughout the allowed ranges.
The derivatives of $\sqrt{1-y^2}$ and $y/\sqrt{1-y^2}$ in those
ranges are $O(s^{-1/2})$ and $O(s^{-3/2})$, respectively.
Consequently the widths for $\cos\varphi$ and $g$ are at most
$K\sqrt s\,e_j(s)$. Taking the product range gives
\[
 e_{j+1}(t)\le K\int_0^t(1+|c|/\sqrt s)e_j(s)\,ds,\qquad
 e_j(t)\le e_0(\tau-R)\frac{[K(t+2|c|\sqrt t)]^j}{j!}.
\]
Indeed the product width is $O((s+|c|\sqrt s)e_j(s))$ before
integration. To obtain the first inequality divide by $t$, use
$s/t\le1$ and $\rho(R+s)\le\rho(R+t)$ for $0<s\le t$, and then
take the supremum. Iteration gives the second inequality. The
slope width is $O(e_j(t)/\sqrt t)$, proving the assertion.
In fact, from the first update onwards both bounds for
$\sin\varphi(R+t)$ are $1-A(R)t+O(t^{3/2})$, and the weighted
slopes have the same limit $1/\sqrt{2A(R)}$ at $R$.
\end{proof}

\smallskip
\noindent\textit{Fixed data and small displacements.}
By Proposition~\ref{oneside}, for fixed $c\ne0$ these bounds
eventually determine the sign of $g_1(\tau)+g_2(\tau)$. Now keep
$R$ fixed and take $C=1$ above. For this initialization no common finite step separates
the two graph intervals as $c\downarrow0$.
At $c=0$ the true normalized slope is strictly inside the initial
interval just to the right of $R$. On that small interval the graph
and cosine are positive. Integration of the strictly increasing
function $s/\sqrt{1-s^2}$ puts the actual graph strictly inside its
bounds. Holding the true cosine fixed shows that the product is
strictly inside its range as well. A further integration and
intersection with the preceding interval preserve strict enclosure
of the normalized slope. Induction therefore gives a graph interval
of positive width at $\tau$ with the true value in its interior.
The two independent intervals coincide there at $c=0$.
Their endpoints vary continuously with $c$ by dominated convergence,
using the common integrable bound $K/\sqrt{r-R}$ for the slopes.
For any fixed finite step their difference still contains zero for
sufficiently small $c>0$. This explains the need to retain $c$ in a
comparison of the pair.

\subsection*{Direct substitution and an example}
Return to the original signs of $g_1,g_2$. In each substitution
take the angles in $(-\pi/2,\pi/2)$ for $r>R$. Superscripts in parentheses count substitutions. Start from
\[
 \sin\symdef{firstsub}{\varphi_1^{(0)}}=-\sin\bm{\varphi_2^{(0)}}
 =\frac{\rho(R)}{\rho(r)},\qquad
 \bm{g_i^{(0)}}=c+\int_R^r\tan\varphi_i^{(0)}\,ds .
\]
Use these graphs and angles in the second integral of~\eqref{old},
with initial terms $\rho(R)$ and $-\rho(R)$ respectively.
Recover $\symdef{secondsub}{g_i^{(1)}}$ by the first integral as long as both updated
normalized slopes lie in $(-1,1)$ for $r>R$. Adding the updates gives
\begin{equation}\label{first}
 \sin\bm{\varphi_1^{(1)}}+\sin\bm{\varphi_2^{(1)}}=-c\,I(r),\qquad
 \symdef{amplitude}{I}(r)=\frac{1}{\rho(r)}\int_R^r\sqrt{\rho(s)^2-\rho(R)^2}\,ds .
\end{equation}
Near $R$, $I(r)\sim\frac23\sqrt{2A(R)}(r-R)^{3/2}$.
Both $\sin\varphi_1^{(1)}$ and $-\sin\varphi_2^{(1)}$
equal $1-A(R)(r-R)+O((r-R)^{3/2})$. The mean value theorem for
$y/\sqrt{1-y^2}$ gives
\[
 \lim_{r\downarrow R}\big((g_1^{(1)})'+(g_2^{(1)})'\big)
 =-\frac{c}{3A(R)} .
\]
This is the exact constant in~\eqref{limit}. It does not imply
a sign for the sum of the graphs at a distant point.

\begin{proposition}\label{counter}
Let $n=2$, $R=-24$, $c=1/2$. The first update is real on
$(-24,-4]$ and
\[
 g_1^{(1)}(-4)+g_2^{(1)}(-4)<0<g_1(-4)+g_2(-4).
\]
\end{proposition}
\begin{proof}
Here $A\ge7/4$. Using $(\rho(R)/\rho)'=-A\rho(R)/\rho$ in the
first integral gives $|g_i^{(0)}|\le1/2+2\pi/7<3/2$.
Since $\rho'\ge7\rho/4$, we have
\[
 |\sin\varphi_i^{(1)}|
 \le\frac{\rho(R)}{\rho(r)}+\frac37\left(1-\frac{\rho(R)}{\rho(r)}\right)<1 .
\]
The derivative of $y/\sqrt{1-y^2}$ is at least one.
Thus $(g_1^{(1)})'+(g_2^{(1)})'\le-c I$ by~\eqref{first}.
For $4\le s\le12$, using $\sqrt{\rho^2-\rho(R)^2}\ge\rho-\rho(R)$ gives
\[
 I(-s)\ge\frac{2-[2+24(24-s)]e^{(s^2-576)/4}}s>\frac{1.9}{s}.
\]
Hence the first sum at $-4$ is at most $c(2-1.9\log 3)<0$.

For either exact graph, while $g>0$ and at a zero of $g'+g$,
\[
 (g'+g)'=g\big[(1+g^2)(A-1/2)-1\big]>0 .
\]
Once $g'+g>0$, positivity of $g$ persists by integration.
This applies immediately to $g_1$. For $g_2$ on $(-24,-23]$,
as long as $g_2>0$ and $g_2'+g_2<0$, we have
$\varphi_2'\ge10(-g_2')$. Hence $1/2-g_2\le\pi/20$.
These signs cannot persist to $-23$, since they would imply
$g_2(-23)\le1/(2e)$. Thus $g_2'+g_2$ crosses zero while $g_2>0$.
Both graphs remain positive to $-4$.
\end{proof}

This is an initial value example. It does not describe a closed
profile or contradict the interval bounds in Proposition~\ref{interval}.

\section{The absolute slope difference at small initial radii}\label{small}

\noindent\textit{Research note by Peng Peng and Codex.}

\smallskip
We return to the inner family $0<R<r_0$ of Appendix~\ref{shooting}
and use its notation $g_R,\varphi_R,h_R,W$. The ratio comparison~\eqref{finite}
raises a question about the size of the difference in~\eqref{difference}.
If we convert the upper bound~\eqref{firstbound} for $\sin\varphi_R$
to an ordinary slope, the resulting approximation is
\begin{equation}\label{approx}
 \symdef{hat}{\widehat g_R'}(r)=
 \left(\frac{\rho(r)^2}{\rho(R)^2}e^{(r-R)^2}-1\right)^{-1/2}.
\end{equation}
We use this expression only for small $R$, when $\rho$ is increasing
on $[R,\bar R]$. At fixed $R<r\le\bar R$ its variation satisfies
\begin{equation}\label{ordinary}
 \lim_{\varepsilon\to0}
 \frac{\widehat g_{R+\varepsilon}'(r)-\widehat g_R'(r)}{\varepsilon}
 =\bigl(A(R)+r-R\bigr)\widehat g_R'(r)
                  \bigl(1+(\widehat g_R'(r))^2\bigr).
\end{equation}

\begin{proposition}\label{smalllimit}
As $R\downarrow0$, the ratio of the two slope variations at the
first horizontal point satisfies
\begin{equation}\label{ratio}
 \lim_{R\downarrow0}\lim_{\varepsilon\to0}
 \frac{g_{R+\varepsilon}'(\bar R)-g_R'(\bar R)}
      {\widehat g_{R+\varepsilon}'(\bar R)-\widehat g_R'(\bar R)}
       =\frac{n-2}{n-1}.
\end{equation}
In the inner limit the evaluation point $\bar R$ is held fixed.
The limit in~\eqref{ratio} is unchanged if $\widehat g_R'$ is
replaced throughout by the approximation from~\eqref{power},
\[
 \symdef{tilde}{\widetilde g_R'}(r)=
 \left((r/R)^{2(n-1)-R^2}-1\right)^{-1/2}.
\]
\end{proposition}

\begin{proof}
\emph{The size of the first arc.}
As before, we omit the subscript $R$ along a fixed branch.
The first-order equation
$(\rho\sin\varphi)'=-\rho g\cos\varphi/2$ gives
\begin{equation}\label{mass}
 \int_R^{\bar R}\rho g\cos\varphi\,dr=2\rho(R).
\end{equation}
By~\eqref{power}, $\sin^2\varphi\le R/r$ for small $R$, so
\begin{equation}\label{size}
 g'\le\sqrt{\frac{R}{r-R}},\qquad
 g(r)\le 2\sqrt{R(r-R)}\le r .
\end{equation}
We recall why $\bar R,x_R\to0$ as $R\downarrow0$.
See also \cite[Lemma~8]{PengC}. Suppose that along a sequence
$\bar R\ge\symdef{lower}{\delta}>0$. On $[\delta/2,\delta]$ we have
$\cos\varphi\ge1/2$ for small $R$. Since $g$ increases,
\eqref{mass} gives $g(\delta/2)\le \symdef{coeffdelta}{C_\delta} R^{n-1}$.
On the other hand, fix $\symdef{scale}{T}>1$. For $TR<\delta/2$ the integral of
$\rho g\cos\varphi$ from $R$ to $TR$ is at most $\symdef{coeffT}{C_T} R^{n+1}$
by \eqref{size}. Hence $\rho\sin\varphi\ge\rho(R)/2$ on $[R,TR]$
for sufficiently small $R$, and
\[
 C_\delta R^{n-1}\ge g(TR)
 \ge \int_R^{TR}\sin\varphi\,dr
 \ge \frac R2\int_1^T s^{1-n}\,ds .
\]
For $n>2$ this is impossible with $T=2$. For $n=2$ choose $T$
so large that $\log T>2C_\delta$. Thus $\bar R\to0$, and
$x_R\le\bar R$ by \eqref{size}.

The integral in \eqref{mass} is at most $x_R\bar R^n/n$.
It follows that $\bar R/R\to\infty$. In particular $2R<\bar R$
for small $R$. Repeating the estimate on $[R,2R]$ gives
$x_R\ge g(2R)\ge R/\symdef{generic}{C}$. Constants below may depend on $n$ but
are independent of small $R$.

\smallskip
\noindent\emph{The effect of dilation.}
To vary both coordinates simultaneously, use~\eqref{increments}
to write
\begin{equation}\label{psi}
 \symdef{dilation}{\psi_R}(r)=\lim_{\varepsilon\to0}
 \frac{g_{(1+\varepsilon)R}((1+\varepsilon)r)/(1+\varepsilon)-g_R(r)}
      {\varepsilon}
 =rg'-g-2R\,\frac{(Wh)'}{W}.
\end{equation}
In particular, $\mathcal Lh=0$ gives
\[
 W\cos^2\varphi\,\psi_R'=RWh+rW\varphi'.
\]
Since $(W\varphi')'=(n-1)Wg'/r^2$, differentiation yields
\begin{equation}\label{dilation}
 \bigl(W\cos^2\varphi\,\psi_R'\bigr)'=W(rg'-g-\psi_R/2).
\end{equation}
In~\eqref{psi} the two arguments scale together.
By the analytic expansion~\eqref{initial},
$\psi_R=O(\sqrt{r-R})$ and $\psi_R'=O((r-R)^{-1/2})$ for each fixed $R$.
Thus $\psi_R$ and $W\cos^2\varphi\,\psi_R'$ tend to zero at $R$.

We have $Wg'\le\rho(R)$, $W\le r^{n-1}$, and by~\eqref{size},
\[
 \frac{1}{W\cos^2\varphi}\le C r^{1-n}
                     \left(\frac r{r-R}\right)^{3/2}.
\]
Using $rR^{n-1}\le Rr^{n-1}$ and $R\le Cx_R$, integrate the
absolute value of the right side of~\eqref{dilation} from $R$ to
$r$. The result is at most
$C(r-R)r^{n-1}(x_R+\|\psi_R\|_\infty)$. Hence
\[
 |\psi_R'(r)|\le C\frac{r^{3/2}}{\sqrt{r-R}}(x_R+\|\psi_R\|_\infty).
\]
Another integration gives
$\|\psi_R\|_\infty\le C\bar R^2(x_R+\|\psi_R\|_\infty)$ on $[R,\bar R]$.
As $\bar R\to0$, this implies $\|\psi_R\|_\infty\le C\bar R^2x_R$.

\smallskip
\noindent\emph{The endpoint variation.}
The weight $W$ increases for small $\bar R$ by~\eqref{W}.
Comparison of the concave graph $g$ with its chord gives
$\int_R^{\bar R} Wg\,dr\ge(x_R/2)\int_R^{\bar R}W\,dr$.
By~\eqref{mass}, \eqref{size} and the preceding estimates,
\[
 \int_R^{\bar R}Wg\,dr=2\rho(R)(1+O(\bar R^2)),\qquad
 \int_R^{\bar R}W(rg'+|\psi_R|)\,dr=O(\bar R^2\rho(R)).
\]
As $Wh\to\rho'(R)$ at the initial point by~\eqref{initialh},
integration of~\eqref{psi} gives
\begin{align*}
 RW(\bar R)h_R(\bar R)
 &=R\rho'(R)-\frac12\int_R^{\bar R}W(g-rg'+\psi_R)\,dr\\
 &=\bigl(n-2+O(\bar R^2)\bigr)\rho(R).
\end{align*}
By~\eqref{increments}, $h_R(\bar R)$ is the variation of the
ordinary slope there since $\cos\varphi_R(\bar R)=1$.

On the other hand, $\bar R/R\to\infty$ and $\bar R\to0$ imply
\[
 \widehat g_R'(\bar R)\longrightarrow0,\qquad
 \frac{W(\bar R)\widehat g_R'(\bar R)}{\rho(R)}\longrightarrow1,
 \qquad R\bigl(A(R)+\bar R-R\bigr)\longrightarrow n-1.
\]
Indeed, $W(\bar R)=\rho(\bar R)e^{-x_R^2/4}$, and the first two
limits follow from~\eqref{approx}. Thus the right side
of~\eqref{ordinary} at $\bar R$, multiplied by $RW(\bar R)$,
equals $(n-1+o(1))\rho(R)$. Division proves~\eqref{ratio}.
For the power bound replace $\widehat g_R'$ by $\widetilde g_R'$ in~\eqref{ordinary} and $r-R$ by
$R\log(r/R)$ and use $R^2\log(\bar R/R)\to0$ to obtain the same limits.
\end{proof}

Since $(n-2)/(n-1)<1$, the actual variation at $\bar R$ is strictly
smaller than the one in~\eqref{ordinary} for all sufficiently small
$R$. By continuity this remains true at some interior $r$ close to
$\bar R$. Fixing this $r$ and taking $\varepsilon>0$ sufficiently
small, we obtain
\[
 0<g_{R+\varepsilon}'(r)-g_R'(r)
   <\widehat g_{R+\varepsilon}'(r)-\widehat g_R'(r).
\]
The explicit estimate can therefore overstate the absolute slope
difference. In dimension two the ratio in~\eqref{ratio} tends to zero.

\section{The initial displacement and the range of the initial radii}\label{extra}

\noindent\textit{Research note by Peng Peng and Codex.}

\subsection{The limiting problem at the cylinder}
In Proposition~\ref{oneside} let $\symdef{gap}{\varepsilon}=\tau-R$ and
$\symdef{rescale}{t}=(r-R)/\varepsilon$, so $0\le t\le1$.
In this subsection we write $g_i(t)$ for $g_i(R+\varepsilon t)$.
Consider the midpoint
\[
 \symdef{mid}{\bar g}(t;\varepsilon,c)=\frac{g_1(t)+g_2(t)}{2}.
\]
We suppress the parameters when there is no ambiguity. Primes on
$g_i$ and $\bar g$ denote derivatives in $t$. We study $\bar g/c$
as $\varepsilon$ and $c$ tend to zero.

Since
\[
 \symdef{Aeps}{A_\varepsilon}(t)=\frac{A(R+\varepsilon t)}{\varepsilon}
     =\frac{1-t}{2}\frac{r+\tau}{r},
\]
we have $\symdef{Azero}{A_0}(t)=1-t$ by continuity. Writing $t(x)=(u(x)-R)/\varepsilon$ in the signed coordinate gives
$t_{xx}=(1+\varepsilon^2t_x^2)(A_\varepsilon(t)+xt_x/2)$,
with $t(c)=t_x(c)=0$.
Use $x$ as the independent variable and set $\symdef{y}{y}(x)=1-t(x)$.
The equation for $t$ becomes
\begin{equation}\label{inversey}
 y_{xx}=-(1+\varepsilon^2y_x^2)
  \left(y+\frac{\varepsilon y^2}{2(\tau-\varepsilon y)}-\frac{x}{2}y_x\right),
 \qquad y(c)=1,\quad y_x(c)=0.
\end{equation}
The limit $\varepsilon=0$ describes the rescaled departure from the cylinder.
For the equation $y_{xx}-xy_x/2+y=0$, the polynomial $1-x^2/2$ and
the function
\begin{equation}\label{fundamental}
 \symdef{odd}{\psi}(x)=\frac{x}{2}e^{x^2/4}+
       \frac{1-x^2/2}{2}\int_0^x e^{s^2/4}\,ds
\end{equation}
form a fundamental pair with Wronskian $e^{x^2/4}$. Primes on $\psi$ denote derivatives in $x$.
Indeed, $\psi'(x)=e^{x^2/4}-(x/2)\int_0^x e^{s^2/4}\,ds$ and
$\psi''(x)=-\frac12\int_0^x e^{s^2/4}\,ds$.
Consequently the limiting solution is
\begin{equation}\label{limsol}
 y(x)=e^{-c^2/4}\big(\psi'(c)(1-x^2/2)+c\psi(x)\big).
\end{equation}

\begin{proposition}\label{response}
Let $\symdef{response}{\bar g_c}(t;0,0)$ denote the derivative of $\bar g$ with respect to the
initial displacement at $\varepsilon=c=0$. With $\bar g/c$ defined by
continuity at $c=0$, for each fixed integer $\symdef{reg}{k}\ge0$, as $(\varepsilon,c)\to(0,0)$ from either side
of the cylinder,
\begin{align}
 \left\|\frac{\bar g}{c}-\bar g_c(\cdot;0,0)\right\|_{\symdef{norm}{C^k([0,1])}}
  &\le \symdef{cjoint}{C_{n,k}}(\varepsilon+c^2),\label{joint}\\
 \bar g_c(t;0,0)&=\tfrac12e^{t/2}+\tfrac{1-t}{2}\int_0^1e^{ts^2/2}\,ds,\nonumber\\
 -\bar g_c'(t;0,0)&=\frac14\int_0^1(1-s^2)e^{ts^2/2}\,ds\ge\frac16 .
 \label{explicit}
\end{align}
In particular the limiting midpoint and inward slope satisfy, as $(\varepsilon,c)\to(0,0)$,
\[
 \lim\frac{\bar g(1)}{c}=\frac{\sqrt e}{2}\mathrel{\symdef{approx}{\approx}}0.824361,\qquad
 \lim\frac{-\bar g'(1)}{c}=\frac12\int_0^1 e^{s^2/2}\,ds
                         -\frac{\sqrt e}{4}\approx0.185299 .
\]
\end{proposition}
\begin{proof}
At $\varepsilon=c=0$, $g_1=-g_2=\sqrt{2t}$. Differentiate
$y(g_i(t))=1-t$ in $c$ using \eqref{limsol}. Both derivatives
equal $\psi(\sqrt{2t})/\sqrt{2t}$ for $t>0$, giving the formula
for $\bar g_c(t;0,0)$ by substitution. Differentiation and integration
of $\frac{d}{ds}(se^{ts^2/2})$ in $s$ give the second.
To justify the expansion uniformly at $t=0$, observe that $t(x)/(x-c)^2$ is smooth in all variables near the initial
point and has positive limit $A_\varepsilon(0)/2$. The two inverse
functions are smooth in $\sqrt t$ with opposite choices of the
square root, so their sum is smooth in $t$. At positive $t$ the
limiting inverses are regular, also at $t=1$. Compactness and smooth
dependence now give a common neighborhood of $(\varepsilon,c)=(0,0)$.
Reflection makes the sum odd in $c$, so $\bar g/c$ extends smoothly and
is even in $c$. Taylor's theorem on $[0,1]$ gives \eqref{joint}
with all the indicated derivatives.
\end{proof}

\subsection{Bounds for the initial radii}
Return to the original variable $r$ and the endpoints $a,b$ of a
simple closed profile. In view of Proposition~\ref{convex}, the
function $w=g_1-g_2$ is strictly concave. We give bounds for $a,b$
which use no reflection symmetry.
\begin{proposition}\label{radii}
Define $0<\symdef{ab}{a_0}<r_0/2$ and $\bm{b_0}>2r_0$ by
\begin{align*}
 \left(\int_{a_0}^{r_0/2}\frac{dr}{\rho(r)}\right)
 \left(\int_{r_0/2}^{r_0}\rho(r)\,dr\right)&=2,\\
 \left(\int_{2r_0}^{b_0}\frac{dr}{\rho(r)}\right)
 \left(\int_{r_0}^{2r_0}\rho(r)\,dr\right)&=2.
\end{align*}
Define the lower bound for the maximum chord length by
\[
 \symdef{wzero}{w_0}=\frac{\min\{\rho(a_0),\rho(b_0)\}}{2\int_0^\infty\rho(r)\,dr}.
\]
Then
\[
 \frac{r_0}{2}\exp\left(-1-\frac{8\pi^2}{(n-1)w_0^2}\right)
 <a<r_0<b<r_0+\frac{4\pi}{w_0}.
\]
\end{proposition}

\begin{proof}
The integrals of $1/\rho$ diverge at zero and at infinity since $n\geq2$,
so $a_0$ and $b_0$ exist and are unique. We first show that $a>a_0$ or
$b<b_0$. Let $w$ attain its maximum at $\symdef{rm}{r_m}$. If $r_m\geq r_0$, use
$[a,r_0]$. If $r_m<r_0$, reflect the outer interval as in Section~\ref{iterationsection}.
On $[-b,-r_0]$ this replaces $g_i(r)$ by $g_i(-r)$ and
$\varphi_i(r)$ by $-\varphi_i(-r)$.
In either case $w'>0$ in the interior by strict concavity.
Denote the chosen interval by $[R,\tau]$. Monotonicity of $\arctan x$
and $x-\arctan x$ gives $w'\geq\varphi_1-\varphi_2>0$. Hence
\[
 \big[\rho(\varphi_1-\varphi_2)\big]'
 =\rho\left[A(\varphi_1-\varphi_2-w')-\frac w2\right]\leq-\frac{\rho w}{2}.
\]
For $R<s<\tau$, use the decrease of $\rho(\varphi_1-\varphi_2)$ on
$[R,s]$ and the increase of $w$ on $[s,\tau]$ to obtain
\begin{align*}
 w(s)&\geq\rho(s)(\varphi_1(s)-\varphi_2(s))\int_R^s\frac{dr}{\rho(r)},\\
 \rho(s)(\varphi_1(s)-\varphi_2(s))&>\frac{w(s)}2\int_s^\tau\rho(r)\,dr .
\end{align*}
The product of the two integrals is strictly less than $2$.
In the first case, if $a<r_0/2$, take $s=r_0/2$ to get $a>a_0$.
In the second case, if $b>2r_0$, take $s=-2r_0$ to get $b<b_0$.
The corresponding bounds are immediate in the remaining cases.

Return to $a\leq r\leq b$ and choose $g$ from $g_1,-g_2$ so that
$g(b)\leq0$. Since $g''<0$, \eqref{ode} gives $g/2+Ag'>0$
for either choice. In particular $g_1(r_0)>0>g_2(r_0)$.
The function $g-w$, which equals $g_2$ or $-g_1$, is convex
and negative at $r_0$. Thus $g\leq w$ on $[r_0,b]$.
On $(a,r_0)$ the quotient $g/\sqrt{r_0^2-r^2}$ is strictly increasing,
since $g/2+Ag'>0$. Given $a\leq r<r_0$ with $g(r)>0$, take
$s=(r+3r_0)/4$. Then
\[
 g(s)\geq g(r)\sqrt{\frac{r_0^2-s^2}{r_0^2-r^2}}>\frac{g(r)}2,\qquad
 (g-w)(s)\leq\frac{(g-w)(r)+3(g-w)(r_0)}4<\frac{g(r)}4 .
\]
Hence $g\leq4w(r_m)$ everywhere. By \eqref{ode}, with $\varphi=\arctan g'$ we have
\[
 (\rho\sin\varphi)'=-\frac{\rho g}{2\sqrt{1+(g')^2}} .
\]
Integration from $a$ to $b$ using \eqref{symend} gives
\[
 2(\rho(a)+\rho(b))\leq4w(r_m)\int_0^\infty\rho(r)\,dr .
\]
Since $a>a_0$ or $b<b_0$ and $\rho$ is increasing up to $r_0$ and
decreasing thereafter, $w(r_m)\geq w_0$.

Finally, subtract the two equations \eqref{ode} for the tangent
angles and integrate by parts. By \eqref{symend} and $w(a)=w(b)=0$,
\[
 2\pi=\int_a^b\left(1+\frac{n-1}{r^2}\right)w(r)\,dr .
\]
Comparison with the two chords joining $(r_m,w(r_m))$ to $(a,0)$ and
$(b,0)$ gives
\[
 \int_a^b w(r)\,dr\geq\frac{w_0(b-a)}2,\qquad
 w(r)\geq w_0\frac{\min\{r-a,b-r\}}{b-a}.
\]
It follows that $b-a<4\pi/w_0$ and
\[
 2\pi\geq\frac{(n-1)w_0}{b-a}\int_a^{(a+b)/2}\frac{r-a}{r^2}\,dr
 =\frac{(n-1)w_0}{b-a}
 \left(\log\frac{a+b}{2a}-1+\frac{2a}{a+b}\right).
\]
Since $a<r_0<b$, these inequalities imply the asserted bounds.
\end{proof}

\clearpage
\section*{List of notation}\label{notation}
\begingroup
\small
\renewcommand{\arraystretch}{1.19}
\setlength{\tabcolsep}{6pt}
\noindent
The last column gives the page on which the notation is introduced.
When a letter is used locally, its meaning is given under the corresponding heading.
The basic solutions $u,g,\theta,\varphi$ are omitted.

\medskip
\notationtable{%
\notationgroup{The profile and its graphs}
\entry{dim}{n}{Dimension of the hypersurface, $n\ge2$.}
\entry{surface}{\Sigma}{Self-shrinking hypersurface in $\mathbb R^{n+1}$.}
\entry{mean}{\vec H}{Mean curvature vector of $\Sigma$.}
\entry{position}{\vec X,\ \vec X^\perp}{Position vector and its normal projection.}
\entry{profile}{\Gamma}{Profile curve in the half-plane $r>0$.}
\entry{coords}{x,\ r}{Axial coordinate and distance from the axis of rotation.}
\entry{arc}{s,\ \dot x}{Euclidean arclength and the derivative $dx/ds$.}
\entry{prime}{\,{}'}{Derivative in the independent variable of the current graph.}
\entry{data}{c,\ R}{Abscissa and radius at a horizontal point of $u$.}
\entry{inv}{g_1,\ g_2}{Right and left inverse branches, $g_1>g_2$.}
\entry{graphs}{u_1,\ u_2}{Lower and upper graphs, $u_1<u_2$.}
\entry{index}{i}{Branch index, $i=1,2$.}
\entry{ang}{\varphi_i}{Angle $\arctan g_i'$ measured from increasing $r$.}
\notationgroup{Section~\ref{weightedsection}. Convexity and weighted curvature}
\entry{cyl}{r_0}{Radius $\sqrt{2(n-1)}$ of the self-shrinking cylinder.}
\entry{coef}{A(r)}{$(n-1)/r-r/2$, the logarithmic derivative of $\rho$.}
\entry{radwt}{\rho(r)}{Radial weight $|r|^{n-1}e^{-r^2/4}$.}
\entry{xends}{x_-,\ x_+}{Minimum and maximum of $x$ on $\Gamma$.}
\entry{Fi}{F_i}{$u_i^2-xu_i u_i'$ on the two graphs.}
\entry{F}{F}{$u^2-xuu'$ for either graph, denoted by $S$ in~\cite{Duan}.}
\entry{component}{(\alpha,\beta)}{Component of $\{u_1>r_0\}$ in the contradiction argument.}
\entry{contact}{t,\ \bar u}{Contact parameter and comparison graph, $\bar u^2=(1-t)r_0^2+tu_2^2$.}
\entry{xzero}{x_0}{Unique zero of $u_1'$.}
\entry{rends}{a,\ b}{Minimum and maximum of $r$ on $\Gamma$.}
\entry{weights}{W_i}{$\rho e^{-g_i^2/4}\cos\varphi_i$, the weights on the inverse graphs.}
\entry{curvature}{Z}{Weighted curvature difference $-\varphi_1'W_1-\varphi_2'W_2$.}
\entry{interval}{I,\ r_*}{Comparison interval and, when $I\ne[a,b]$, its endpoint in $(a,b)$.}
\notationgroup{Limits and estimates}
\entry{bigO}{f=O(k)}{$|f|\le K|k|$ for a fixed constant in the stated limit.}
\entry{littleo}{f=o(k)}{$f/k\to0$.}
\entry{sim}{f\sim k}{$f/k\to1$.}
\entry{compare}{f\asymp k}{For $f,k>0$, the ratio $f/k$ stays between two positive constants. See the estimate for $M$ on page~\sympage{Mbound}.}
\entry{approx}{\approx}{Numerical approximation.}
}

\newpage
\renewcommand{\arraystretch}{1.16}
{\centering\normalsize\scshape Notation in Sections~\ref{iterationsection}--\ref{distsection}\par}
\medskip
\notationtable{%
\notationgroup{Section~\ref{iterationsection}. Signed radii and the normalized determinant}
\entry{signed}{R,\ \tau}{Signed radii $(a,r_0)$ or $(-b,-r_0)$. The physical radius is $|r|$.}
\entry{displacement}{c}{Common initial value $g_1(R)=g_2(R)$ at the chosen end.}
\entry{chord}{w,\ D}{Chord length $w=g_1-g_2$ and sum $D=g_1+g_2$.}
\entry{det}{X}{Normalized determinant $(g_2g_1'-g_1g_2')/(\varphi_2'-\varphi_1')$.}
\entry{log}{Y}{Logarithmic ratio $\log(-\varphi_1'/\varphi_2')$.}
\entry{meanlog}{L(s,t)}{Logarithmic mean of $s,t>0$, with $L(s,s)=s$.}
\entry{lambda}{\lambda,\ N}{$L(-\varphi_1',\varphi_2')/(\varphi_2'-\varphi_1')$ and $L(1+(g_1')^2,1+(g_2')^2)$.}
\entry{B}{B_X,\ B_Y}{Coefficients of $(g_1')^2-(g_2')^2$ in~\eqref{xd} and of $X$ in~\eqref{yd}.}
\entry{YX}{Y[X]}{Solution of~\eqref{positive} with $Y(R)=0$ for a prescribed $X$.}
\entry{E}{E_X}{Solution of the homogeneous equation for $X$ with $E_X(R)=1$.}
\entry{xiter}{X_j,\ j\ge0}{Iterates in~\eqref{update} starting from $X_0=cE_X/A(R)$.}
\entry{K}{K,\ \delta}{A positive constant in estimates and a cutoff at $R+\delta$.}
\entry{Toper}{\mathcal T}{Linear integral operator in the convergence argument.}
\entry{space}{C[R,\tau],\ \|\cdot\|_\infty}{Continuous functions on $[R,\tau]$ and the supremum norm.}
\entry{coupled}{\widetilde X_j,\ \widetilde Y_j}{Simultaneous approximations to $X,Y$ following~\eqref{update}.}
\entry{first}{T}{First zero of $\varphi_2'$ after $R$, or $\tau$ if there is none.}
\notationgroup{Section~\ref{pairedsection}. The two weighted slopes}
\entry{slope}{J}{Negative of twice the weighted mean of $g_1'$ and $g_2'$.}
\entry{Ztrial}{Z[f],\ \Delta_W[k]}{Integral operators in~\eqref{pop} on trial functions $f,k$.}
\entry{relative}{\Delta_W}{Relative difference $(W_2-W_1)/(W_1+W_2)=\Delta_W[D]$.}
\entry{right}{\mathcal I[J,D]}{Right-hand side of~\eqref{pode} with the weights held fixed.}
\entry{EJ}{E_J}{Homogeneous solution of~\eqref{pode} with $E_J(R)=1$.}
\entry{jd}{J_j,\ D_j}{Iterates in~\eqref{pupdate}, starting with $J_{-1}=D_{-1}=0$.}
\notationgroup{Section~\ref{distsection}. Equal distances from the origin}
\entry{dist}{\mathcal R,\mathcal R_{\min},\mathcal R_{\max}}{Polar radius $\sqrt{x^2+r^2}$ and its extreme values on $\Gamma$.}
\entry{logd}{t,\ t_0}{Increasing parameter $\log\mathcal R$ or $-\log\mathcal R$ and its initial value.}
\entry{tone}{t_1}{Value of $t$ at $\mathcal R=\sqrt{2n}$.}
\entry{Astar}{A_*}{Logarithmic derivative of $\mathcal R^n e^{-\mathcal R^2/4}$ with respect to $t$.}
\entry{alpha}{\alpha}{Polar angle $\arctan(x/r)$ measured from the $r$-axis.}
\entry{parcs}{x_i,\ \alpha_i}{Abscissae $x_1>x_2$ and angles on the same circle.}
\entry{G}{G_i,\ c_*}{$G_i=x_i/\mathcal R=\sin\alpha_i$ and $c_*=G_1(t_0)=G_2(t_0)$.}
\entry{pw}{w,\ D,\ \lambda_i}{$G_1-G_2$, $G_1+G_2$ and $1+(\alpha_i')^2$, with primes in $t$.}
\entry{pweight}{W_i,\ W_{\rm tot}}{Polar weights and their sum $W_{\rm tot}=W_1+W_2$.}
\entry{pJ}{J,\ Z,\ \Delta_W}{$-2\sum_i W_iG_i'/W_{\rm tot}$, $\sum_i W_i(nG_i+A_*G_i')$ and $(W_2-W_1)/W_{\rm tot}$.}
\entry{pL}{L_*}{Positive divided difference in~\eqref{polarZ}, extended by continuity.}
\entry{pB}{B_*}{Coefficient in the equation~\eqref{polarJ} for $J$.}
\entry{leading}{C_0,\ C_1}{Leading coefficients of $|G_i-c_*|$ and $W_i$ at $t_0$.}
\entry{pops}{Z[f],\ \Delta_W[k]}{Integral operators from~\eqref{polarZ} acting on trial functions $f,k$.}
\entry{pI}{\mathcal I[J,D],\ E_{J,*}}{Right-hand side of~\eqref{polarJ} and homogeneous solution with $E_{J,*}(t_0)=1$.}
\entry{piter}{J_j,\ D_j}{Iterates in~\eqref{polarupdate} with respect to $t$.}
}

\newpage
\renewcommand{\arraystretch}{1.25}
{\centering\normalsize\scshape Notation for the last symmetry proof and uniqueness\par}
\medskip
\notationtable{%
\notationgroup{Section~\ref{directsection}. The sum of the inverse functions}
\entry{widthint}{[\alpha,\beta],\ \ell}{Test interval containing $0$, of length $\ell=\sqrt{37}/2$.}
\entry{test}{q}{Test function $(x-\alpha)(\beta-x)$ in Lemma~\ref{width}.}
\entry{P}{\mathcal P}{Linear operator in~\eqref{direct} with coefficients evaluated on the given graphs. It satisfies $\mathcal P D=0$.}
\entry{comparison}{f}{Positive comparison function in~\eqref{explicitf}.}
\entry{scaled}{t}{The variable $r^2/(n-1)$ used to differentiate $f$.}
\entry{shift}{\varepsilon,\ f_\varepsilon}{A small positive shift and the translated function $f(r-\varepsilon)$.}
\entry{M}{M}{Integrating factor for the quotient $D/f_\varepsilon$ in~\eqref{scalar}.}
\entry{Mbound}{K_1,\ K_2}{Positive lower and upper bounds for $M(r)/(r-R)^{3/2}$ as $r\downarrow R$. This is the meaning of $M\asymp(r-R)^{3/2}$.}
\entry{scalariter}{D_j}{Scalar iterates defined by~\eqref{scalar} starting at $D_{-1}=0$.}
\notationgroup{Shooting from the axis}
\entry{shoot}{u_R,\ g_R,\ \varphi_R}{Shooting solution with $u_R(0)=R$, $u_R'(0)=0$, its inverse for $x>0$ and the angle in~\eqref{g}.}
\entry{endpoint}{x_R,\ \bar R}{Signed coordinates of the first point where $g_R'=0$. The branch is short if $x_R<\sqrt2$.}
\entry{loci}{L_1,\ L_2}{Loci of $(x_R,-\bar R)$ for $R<-\sqrt{2n}$ and $(x_R,\bar R)$ for $0<R<r_0$, respectively.}
\entry{eta}{\eta_R}{Quantity in~\eqref{eta} used in the angle comparison of~\cite{PengC,PengU}.}
\entry{center}{\vec q}{Image of the origin under a rotation preserving $\Sigma$.}
\notationgroup{Appendix~\ref{shooting}. Variation of the initial radius}
\entry{hR}{h_R,\ \varepsilon}{Variation of $\varphi_R$ at fixed $r$ under $R\mapsto R+\varepsilon$, as in~\eqref{h}.}
\entry{tworadii}{R_i,\ \bar R_i}{Two initial radii in the same family and the corresponding terminal radii, $i=1,2$.}
\entry{kr}{k_R}{Absolute difference $|r_0^2-R^2|$ for either family.}
\entry{thetastar}{\theta_*}{Comparison angle $\arcsin(x/\sqrt2)$.}
\entry{weight}{W}{Weight $\rho e^{-g^2/4}\cos\varphi$ on one shooting branch.}
\entry{h}{h}{Abbreviation for $h_R$ with $R$ fixed.}
\entry{hstart}{h_{R,0}}{Initial approximation $g'(r)(A(R)+r-R)$.}
\entry{linear}{\mathcal L}{Linearized operator $\mathcal L h=((Wh)'/W)'+h/(2\cos^2\varphi)$.}
\entry{hiter}{h_{R,j}}{Approximation to $h_R$ after $j$ iterations of~\eqref{iteration}.}
\entry{kernel}{K_R(r,s)}{Volterra kernel in~\eqref{kernel}, positive for $R<s<r\le\bar R$.}
\entry{bound}{C}{An upper bound for $K_R$ with $R$ fixed.}
\entry{hpower}{\widetilde h_{R,0},\ t}{Alternative initial approximation $g'(r)(A(R)+R\log t)$ with $t=r/R$ on the outer branch.}
\entry{hbar}{\bar h}{Comparison function $A(R)g'+g/2$ associated with $\eta_R$.}
}

\newpage
\renewcommand{\arraystretch}{1.37}
{\centering\normalsize\scshape Notation for the supplementary estimates\par}
\medskip
\notationtable{%
\notationgroup{Appendix~\ref{original}. Upper and lower bounds for one graph}
\entry{cb}{C,\ \delta}{Prescribed bound $|c|\le C$ and length of the initial interval $[R,R+\delta]$.}
\entry{m}{m}{Positive lower bound for $\cos\varphi$ on $[R+\delta,\tau]$.}
\entry{err}{e_j(t)}{Supremum over $0<s\le t$ of the width of the $j$th interval for $\sin\varphi(R+s)$ divided by $s$.}
\entry{firstsub}{g_i^{(0)},\ \varphi_i^{(0)}}{Initial graphs and angles obtained by taking $\sin\varphi_i^{(0)}=(-1)^{i+1}\rho(R)/\rho(r)$.}
\entry{secondsub}{g_i^{(1)},\ \varphi_i^{(1)}}{Graphs and angles after one substitution in~\eqref{old}.}
\entry{amplitude}{I(r)}{Positive integral in~\eqref{first} giving the coefficient of $-c$ in the sum of the two updated sines.}
\notationgroup{Appendix~\ref{small}. Small initial radii}
\entry{hat}{\widehat g_R'}{Slope approximation from the exponential bound~\eqref{firstbound}, defined in~\eqref{approx}.}
\entry{tilde}{\widetilde g_R'}{Slope approximation from the power bound~\eqref{power}.}
\entry{lower}{\delta}{Hypothetical positive lower bound for $\bar R$ along a sequence $R\downarrow0$.}
\entry{scale}{T}{Fixed scale factor $T>1$ used to estimate $g(TR)$.}
\entry{coeffdelta}{C_\delta,\ C_T}{Constants independent of $R$ for fixed $\delta$ and $T$, respectively.}
\entry{generic}{C}{Positive constant independent of $R$ for small $R$.}
\entry{dilation}{\psi_R}{Variation under simultaneous dilation of the initial radius and the independent variable, defined in~\eqref{psi}.}
\notationgroup{Appendix~\ref{extra}. The limiting problem at the cylinder}
\entry{gap}{\varepsilon,\ t}{Length $\tau-R$ of the signed interval and coordinate $t=(r-R)/\varepsilon$ in $[0,1]$.}
\entry{mid}{\bar g(t;\varepsilon,c)}{Midpoint $(g_1(t)+g_2(t))/2$ in the rescaled coordinate.}
\entry{Aeps}{A_\varepsilon,\ A_0}{Rescaled coefficient $A(R+\varepsilon t)/\varepsilon$ and its limit $1-t$.}
\entry{y}{y(x)}{$1-t(x)$, where $t(x)=(u(x)-R)/\varepsilon$.}
\entry{odd}{\psi}{Odd solution of the limiting equation with $\psi'(0)=1$.}
\entry{response}{\bar g_c(t;0,0)}{Derivative of the midpoint with respect to the displacement $c$ at $\varepsilon=c=0$.}
\entry{reg}{k,\ \|\cdot\|_{C^k([0,1])}}{Nonnegative integer and norm controlling the function and its derivatives in $t$ through order $k$.}
\entry{cjoint}{C_{n,k}}{Constant in~\eqref{joint} depending only on $n$ and $k$.}
\notationgroup{Appendix~\ref{extra}. Bounds for the extreme radii}
\entry{ab}{a_0,\ b_0}{Auxiliary radii defined by the two integral equations in Proposition~\ref{radii}.}
\entry{wzero}{w_0}{Positive lower bound for the maximum chord length.}
\entry{rm}{r_m}{Radius at which $w=g_1-g_2$ attains its maximum.}
}
\endgroup

\clearpage
\section*{Use of artificial intelligence}
The author used an AI assistant as a reasoning tool in exploring the estimates. The assistant also helped with drafting and revising the English text.

\end{document}